\documentclass[12pt,final]{amsart}
\usepackage[dvipsnames]{xcolor}
\usepackage{amsmath,amssymb,amsthm,mathtools,mathrsfs}
\usepackage[unicode,colorlinks=true,linkcolor=Red,citecolor=Green,urlcolor=black]{hyperref}
\hypersetup{pdftitle={The anisotropic Calderón problem and its linearizations from local boundary measurements},
 pdfauthor={Cătălin I. Cârstea, Ali Feizmohammadi, Katya Krupchyk and Gunther Uhlmann},
 pdfsubject={Local boundary measurements on Riemannian manifolds},
 pdfkeywords={Calderon problem, magnetic potentials, partial data, linearization, mixed Green kernels}}
\allowdisplaybreaks[1]
\numberwithin{equation}{section}
\newtheorem{theorem}{Theorem}[section]
\newtheorem{proposition}[theorem]{Proposition}
\newtheorem{lemma}[theorem]{Lemma}
\newtheorem{corollary}[theorem]{Corollary}
\theoremstyle{remark}
\newtheorem{remark}[theorem]{Remark}
\newtheorem*{convention}{Remark}
\def\p{\partial}
\renewcommand{\leq}{\leqslant}
\renewcommand{\geq}{\geqslant}

\newcommand{\R}{\mathbb R}
\newcommand{\C}{\mathbb C}
\newcommand{\Id}{\operatorname{Id}}
\newcommand{\tr}{\operatorname{tr}}
\newcommand{\Div}{\operatorname{div}}
\newcommand{\supp}{\operatorname{supp}}
\newcommand{\Sym}{\operatorname{Sym}}
\newcommand{\norm}[1]{\lVert #1\rVert}

\newcommand{\dd}{\,\mathrm d}
\newcommand{\diag}{\operatorname{diag}}
\newcommand{\Hess}{\operatorname{Hess}}

\newcommand{\RR}{\mathscr R}
\newcommand{\A}{\mathcal A}
\newcommand{\J}{\mathcal J}
\newcommand{\E}{\mathcal E}
\newcommand{\Del}{\delta_{\diag}}
\newcommand{\Lt}{\mathrm t}
\newcommand{\eps}{\varepsilon}
\newcommand{\cx}{\mathbb C^\times}
\title[The anisotropic Calder\'on problem and its linearizations]{The anisotropic Calder\'on problem and its linearizations from local boundary measurements}

\author[C\^arstea]{C\u{a}t\u{a}lin I. C\^arstea}
\address{Department of Applied Mathematics, National Yang Ming Chiao Tung University, 1001 Ta Hsueh Road, Hsinchu 30050, Taiwan}
\email{\href{mailto:carstea@nycu.edu.tw}{carstea@nycu.edu.tw}}
\author[Feizmohammadi]{Ali Feizmohammadi}
\address{Department of Mathematics, University of Toronto, Bahen Centre, 40 St. George St., Toronto, Ontario, Canada, M5S 2E4}
\email{\href{mailto:ali.feizmohammadi@utoronto.ca}{ali.feizmohammadi@utoronto.ca}}
\author[Krupchyk]{Katya Krupchyk}
\address{Department of Mathematics, University of California, Irvine, California, USA}
\email{\href{mailto:katya.krupchyk@uci.edu}{katya.krupchyk@uci.edu}}
\author[Uhlmann]{Gunther Uhlmann}
\address{Department of Mathematics, University of Washington, Seattle, Washington, USA}
\email{\href{mailto:guhlmann@uw.edu}{guhlmann@uw.edu}}
\date{}
\begin{document}

\begin{abstract}
We consider the inverse boundary problem for the magnetic
Schr\"odinger equation on a smooth compact connected Riemannian
manifold with smooth nonempty boundary. In dimension at least
three we prove that the Cauchy data on an arbitrary nonempty
open subset of the boundary determine the manifold, the metric
and the smooth complex-valued magnetic and electric potentials
up to the natural gauge invariances. In the same dimensions we characterize the $L^2$ kernel of the
linearization of the local Dirichlet-to-Neumann map for the
Laplace--Beltrami operator with respect to the metric.
In dimension at least two we prove that the linear span of
products of solutions of two possibly different magnetic
Schr\"odinger equations with Dirichlet data supported in any
prescribed nonempty open subset of the boundary is dense in
$L^2$, which gives injectivity of the linearization with
respect to the electric potential whenever the local
Dirichlet-to-Neumann map is defined. We reduce all three problems to a single local theorem for
mixed Green kernels. We adapt the continuation argument
developed in \cite{OAI,OAIunit}. Our main observation is
that the convexity of the distance function used to continue a
mixed Green kernel also yields a direct $L^2$ estimate for the
kernel near the diagonal. This replaces the estimate for the
transfer density on shrinking spheres. We combine the kernel
estimate with moment identities to recover the coefficients.
The proof of the local theorem concludes with a limiting
argument in the two linearized cases and a point of contact
argument in the nonlinear case. The three main theorems are also formalized in Lean 4, and their proofs have been checked by the Lean kernel. 

\end{abstract}
\maketitle

\section{Introduction}

Let $(M,g)$ be a smooth compact connected Riemannian manifold of
dimension $n\geq3$ with smooth nonempty boundary $\p M$, and let
$\Gamma\subset\p M$ be a nonempty open set. We consider the
anisotropic Calder\'on problem for the magnetic Schr\"odinger equation
$P_{g,A,q}u=0$ in $M$, where
\begin{equation}\label{Schrodinger}
 \begin{aligned}
 P_{g,A,q}u&=d_{\overline A}^{\,*}d_Au+qu\\
           &=-J^{-1}(\p_j+iA_j)\big(Jg^{jk}(\p_k+iA_k)u\big)+qu,
 \qquad J=\sqrt{\det g}.
 \end{aligned}
\end{equation}
Here $A\in C^\infty(M;T^*M\otimes\C)$ and $q\in C^\infty(M;\C)$
are the magnetic and electric potentials, respectively. We write
$d_Au=du+iuA$, and $*$ denotes the formal Hermitian adjoint.
In local coordinates $g=(g_{jk})$, $(g^{jk})=g^{-1}$,
$\p_j=\p/\p x^j$, and $dV_g=J\dd x$ is the Riemannian volume
measure. Repeated coordinate indices are summed unless fixed.

Let $\nu_g$ be the exterior unit normal to $\p M$ and let $dS_g$
be the induced surface measure. Since the boundary metric is
unknown, we take as Neumann data the density
\[
 \mathcal N_{g,A}u=(\p_{\nu_g}u+iA(\nu_g)u)\,dS_g.
\]
The local Cauchy data set is defined by
\begin{equation}\label{cauchy}
 \begin{split}
 \mathcal C^\Gamma_{g,A,q}
 =\big\{(f,\mathcal N_{g,A}u|_\Gamma)
   :\ &f\in C_c^\infty(\Gamma),\ u\in H^2(M),\\
      &P_{g,A,q}u=0\ \text{in } M,\quad u|_{\p M}=f\big\},
 \end{split}
\end{equation}
where $f$ is extended by zero to $\p M$. If zero is not a
Dirichlet eigenvalue, \eqref{cauchy} is the
graph of the local Dirichlet-to-Neumann map $\Lambda^\Gamma_{g,A,q}$,
with $\langle\Lambda^\Gamma_{g,A,q}f,h\rangle
=\int_\Gamma h\,\mathcal N_{g,A}u$ for $h\in C_c^\infty(\Gamma)$.
Our results for Cauchy data require no spectral assumption.

\subsection{The nonlinear problem}
Besides diffeomorphisms fixing $\Gamma$ pointwise, there are
two gauge invariances.
For $c\in C^\infty(M;\R_+)$ and $\kappa\in C^\infty(M;\cx)$ set
\begin{equation}\label{gauge}
 g_c=c^{4/(n-2)}g,\quad A_\kappa=A-i\kappa^{-1}d\kappa,\quad
 q_c=c^{-(n+2)/(n-2)}(-\Delta_g+q)c .
\end{equation}
Here $\R_+=(0,\infty)$, $\C^\times=\C\setminus\{0\}$ and
$\Delta_g=\Div_g\nabla_g$, where $\nabla_g$ and $\Div_g$ denote
the gradient and divergence. Using $d_A(\kappa v)=\kappa d_{A_\kappa}v$
and $\sqrt{\det g_c}\,g_c^{-1}=c^2Jg^{-1}$, we obtain
\begin{equation}\label{gauge_identity}
 \begin{aligned}
 P_{g_c,A_\kappa,q_c}v
    &=c^{-(n+2)/(n-2)}\kappa^{-1}P_{g,A,q}(c\kappa v),\\
 \mathcal N_{g_c,A_\kappa}v
    &=(c/\kappa)\mathcal N_{g,A}(c\kappa v)
                         -cv(\p_{\nu_g}c)\,dS_g.
 \end{aligned}
\end{equation}
Thus $\mathcal C^\Gamma_{g_c,A_\kappa,q_c}=\mathcal C^\Gamma_{g,A,q}$
if $c=\kappa=1$ and $\p_{\nu_g}c=0$ on $\Gamma$. The function
$\kappa$ need not have a single-valued logarithm.

These are the only obstructions to uniqueness.
\begin{theorem}\label{thm_main}
Let $(M_j,g_j)$, $A_j$ and $q_j$, $j=1,2$, be as above, with
$\dim M_j=n\geq3$. Let $\Gamma_j\subset\p M_j$ be nonempty open
sets and let $\iota:\Gamma_1\to\Gamma_2$ be a given diffeomorphism.
For a function $f$ and a density $\mu$ on $\Gamma_2$ write
$\iota^*(f,\mu)=(f\circ\iota,\iota^*\mu)$. Then
\[
       \mathcal C^{\Gamma_1}_{g_1,A_1,q_1}\subseteq
       \iota^*\mathcal C^{\Gamma_2}_{g_2,A_2,q_2}
\]
if and only if there exist a smooth diffeomorphism
$\Phi:M_1\to M_2$ with $\Phi|_{\Gamma_1}=\iota$ and functions
$c\in C^\infty(M_1;\R_+)$, $\kappa\in C^\infty(M_1;\cx)$
such that
\begin{equation}\label{gauge_eq}
 \begin{gathered}
 \Phi^*g_2=c^{4/(n-2)}g_1,\qquad
 \Phi^*A_2=A_1-i\kappa^{-1}d\kappa,\\
 \Phi^*q_2=c^{-(n+2)/(n-2)}(-\Delta_{g_1}+q_1)c,\qquad
 c|_{\Gamma_1}=\kappa|_{\Gamma_1}=1,\quad \p_{\nu_{g_1}}c|_{\Gamma_1}=0 .
 \end{gathered}
\end{equation}
\end{theorem}

The sets $\Gamma_j$ need not be connected. We henceforth identify
them by $\iota$ and write $\Gamma$ for the common set.
Pulling back by $\Phi$ and using \eqref{gauge_identity}, we see that
\eqref{gauge_eq} implies equality of the Cauchy data sets.

After this pullback, write
$J_j=\sqrt{\det g_j}$ and $\A_j=J_jP_{g_j,A_j,q_j}$ in common
coordinates. For these operators taking functions to densities,
the interior identities in \eqref{gauge_eq} are equivalent to
\begin{equation}\label{densitygauge}
 \A_2=b\A_1(a\,\cdot),\qquad a=c\kappa,\quad b=c/\kappa .
\end{equation}
Indeed, \eqref{densitygauge} follows from \eqref{gauge_identity}. Conversely,
if $\A_2=b\A_1(a\,\cdot)$ with $ab>0$, taking determinants in
$J_2g_2^{-1}=abJ_1g_1^{-1}$ gives $g_2=(ab)^{2/(n-2)}g_1$.
Set $c=(ab)^{1/2}$ and $\kappa=a/c$. Comparing the lower order
terms in \eqref{gauge_identity} gives the identities for $A_2,q_2$.

\begin{corollary}\label{cor_pure}
Assume the inclusion of the Cauchy data sets in Theorem~\ref{thm_main}.
\begin{enumerate}
\item[(i)] If $q_1=q_2=q_*$ for some constant $q_*\in\C$, then
$\Phi$ is an isometry and $\Phi^*A_2=A_1-i\kappa^{-1}d\kappa$.
\item[(ii)] If $(M_1,g_1)=(M_2,g_2)$ and $\iota=\Id_\Gamma$, then
$q_1=q_2$ and $A_2=A_1-i\kappa^{-1}d\kappa$.
\end{enumerate}
In both cases $\kappa\in C^\infty(M_1;\cx)$ and $\kappa|_\Gamma=1$.
\end{corollary}

Part~(i) requires no a priori relation between $A_1$ and $A_2$,
since the transformation of $q$ in \eqref{gauge} is independent of $A$.

\begin{convention}
For part~(ii) it is essential to use $d_{\overline A}^{\,*}d_A$
in \eqref{Schrodinger} when $A$ is complex. Indeed, let
$A=iB$, where $B$ is a smooth real one-form supported in
$M^\circ$, the interior of $M$, with $dB\ne0$. Writing
$B^\sharp=g^{-1}B$ for the metric dual of $B$, we have
$(d-B)^*(d-B)=-\Delta_g+\Div_g B^\sharp+|B|_g^2$.
Thus for $q=-\Div_g B^\sharp-|B|_g^2$ the operator $d_A^*d_A+q$
has the same Cauchy data as $-\Delta_g$, although $dA\ne0$.
\end{convention}

\subsection{The two linearized problems}
We first linearize $\Lambda_{g,0,0}^\Gamma$ with respect to the
metric. Let $\Sym^2T^*M$ denote the bundle of real symmetric
covariant $2$-tensors. For such a tensor $k$ we define $b(k)$
by its action on covectors,
\[
 b(k)(\xi,\eta)=\tfrac12(\tr_g k)\langle\xi,\eta\rangle_g
                         -k(\xi^\sharp,\eta^\sharp).
\]
Here $\tr_g k=g^{ij}k_{ij}$, $\langle\xi,\eta\rangle_g=g^{ij}\xi_i\eta_j$
and $\xi^\sharp=g^{-1}\xi$. In particular,
$b(k)(du,dv)=b(k)^{ij}\p_i u\,\p_j v$ and $\nabla_g u=(du)^\sharp$.

Let $u_f$ be the harmonic extension of $f$. For smooth $k$ and
$f,h\in C_c^\infty(\Gamma)$ we have
\[
 \left.\frac{d}{dt}\right|_{t=0}
 \langle\Lambda_{g+tk,0,0}^\Gamma f,h\rangle
       =\int_M b(k)(du_f,du_h)\,dV_g .
\]
Indeed, $b(k)\,dV_g$ is the variation of $g^{-1}dV_g$, and the
variations of the harmonic extensions have zero trace. For each
$f,h$ the right hand side extends continuously to $k\in L^2$.

If $\Phi_t$ is the flow of a smooth vector field $X$ tangent
to $\p M$, the Lie derivative of $g$ along $X$ is given by
\[
 \left.\frac{d}{dt}\right|_{t=0}\Phi_t^*g=\mathcal L_Xg,\qquad
 (\mathcal L_Xg)_{ij}=\nabla_iX_j+\nabla_jX_i .
\]
Here $X_j=g_{jk}X^k$ and $\nabla$ is the Levi-Civita connection
of $g$. For $X\in H^1(M;TM)$ the coordinate formula defines
$\mathcal L_Xg$ by weak differentiation.

\begin{theorem}\label{thm_tensor}
Let $n\geq3$ and let $k\in L^2(M;\Sym^2T^*M)$. Then
\begin{equation}\label{density_eq}
       \int_M b(k)(du,dv)\,dV_g=0
\end{equation}
for all harmonic functions $u,v$ with traces in $C_c^\infty(\Gamma)$
if and only if $k=\mathcal L_Xg$ for some $X\in H^1(M;TM)$
tangent to $\p M$ and vanishing on $\Gamma$ in the sense of traces.
\end{theorem}

For smooth $X$ as in the theorem the flow fixes $\Gamma$ pointwise.
Elsewhere on $\p M$ the tangential component of $X$ may be nonzero.
Since $k\mapsto b(k)$ is invertible for $n\geq3$, the theorem
also describes the $L^2$ orthogonal complement of the span of
$du\odot dv=\tfrac12(du\otimes dv+dv\otimes du)$. Here we use
metric duality and may take $u,v$ real by bilinearity.

\begin{corollary}\label{cor_scalar}
The linear span of $\langle du,dv\rangle_g$, with $u,v$ as in
Theorem~\ref{thm_tensor}, is dense in $L^2(M)$.
\end{corollary}

For the electric potential we allow $n\geq2$ and $q\in L^\infty(M;\C)$,
keeping $A$ smooth and \eqref{cauchy} unchanged. We denote by
$\top$ the formal transpose for the complex bilinear pairing
$\int_M uv\dd V_g$. Thus $P_{g,A,q}^\top=P_{g,-A,q}$, since for
$u,v\in C_c^\infty(M^\circ)$,
\[
 \int_M(P_{g,A,q}u)v\dd V_g
 =\int_M\big(\langle d_Au,d_{-A}v\rangle_g+quv\big)\dd V_g,
\]
where we extend the metric pairing by complex bilinearity.

Assume for the moment that zero is not a Dirichlet eigenvalue
of $P=P_{g,A,q}$. For $h,l\in C_c^\infty(\Gamma)$ let $v$ and
$u$ solve $Pv=0$ and $P^\top u=0$ with boundary values $h$ and
$l$, respectively. For $f\in L^\infty(M;\C)$ we have
\begin{equation}\label{eq_dq}
 \left.\frac{d}{dt}\right|_{t=0}
 \langle\Lambda^\Gamma_{g,A,q+tf}h,l\rangle
             =\int_M fuv\,dV_g .
\end{equation}
Indeed, if $v_t$ solves $(P+tf)v_t=0$ with trace $h$, then
$\dot v=\p_t v_t|_{t=0}$ satisfies $P\dot v=-fv$ and
$\dot v|_{\p M}=0$. Green's formula gives \eqref{eq_dq}.
By elliptic regularity and Sobolev iteration,
$u,v\in W^{2,p}(M)$ for all $1<p<\infty$. Hence the right
hand side extends continuously to $f\in L^2(M)$.

The linearization on $L^2(M;\C)$ is understood in terms of
these extended pairings for all $h,l\in C_c^\infty(\Gamma)$.
Its injectivity is equivalent to density of the span of $uv$
in $L^2(M;\C)$. We prove this density for two possibly different
operators, allowing zero to be a Dirichlet eigenvalue of either.

\begin{theorem}\label{thm_electric}
Let $n\geq2$ and let $A_j\in C^\infty(M;T^*M\otimes\C)$,
$q_j\in L^\infty(M;\C)$, $j=1,2$. Suppose that $f\in L^2(M;\C)$
satisfies
\begin{equation}\label{prodreal}
                \int_M fuv\,dV_g=0
\end{equation}
for all $u,v\in H^2(M)$ such that
\[
 P_{g,-A_1,q_1}u=P_{g,A_2,q_2}v=0,\qquad
 u|_{\p M},v|_{\p M}\in C_c^\infty(\Gamma).
\]
Then $f=0$.
\end{theorem}

The minus sign comes from the transpose. Taking $A_1=A_2=A$ and
$q_1=q_2=q$ gives injectivity whenever \eqref{eq_dq} is defined.
With $A$ fixed
we also obtain the following nonlinear result.

\begin{corollary}\label{cor_q}
Let $n\geq2$, and let $(M,g)$ and $A\in C^\infty(M;T^*M\otimes\C)$
be fixed. If $q_j\in L^\infty(M;\C)$, $j=1,2$, and
$\mathcal C^\Gamma_{g,A,q_1}\subseteq\mathcal C^\Gamma_{g,A,q_2}$,
then $q_1=q_2$.
\end{corollary}

\subsection{Previous literature}

In 1980, A.~P.~Calder\'on \cite{Calderon} asked whether the
electrical conductivity of a body can be determined from voltage
and current measurements on its boundary. The conductivity is
a positive scalar function in an isotropic medium and a positive
definite symmetric matrix field in an anisotropic medium.
Calder\'on's problem has played a central role in the development
of the theory of inverse problems for partial differential
equations, serving as a prototype for the recovery of coefficients
and geometry from boundary measurements.

In its geometric formulation, the anisotropic Calder\'on problem
asks whether the knowledge of the Cauchy data of harmonic
functions on $\p M$ determines the Riemannian manifold $(M,g)$
up to an isometry fixing the boundary pointwise. More generally,
given an arbitrary nonempty open set $\Gamma\subset\p M$, one
asks whether the local Cauchy data set $\mathcal C^\Gamma_{g,0,0}$
determines $(M,g)$ up to an isometry fixing $\Gamma$ pointwise.

In dimension two, the anisotropic Calder\'on problem was solved in
\cite{LaU} for smooth Riemannian surfaces with local boundary
data, up to an additional gauge arising from the conformal
invariance of the Laplace equation. For the Schr\"odinger
equation, see \cite{GT} for the recovery of the potential on a
fixed Riemann surface from local boundary data and \cite{CLT}
for the simultaneous recovery of the surface, the metric and
the potential from full boundary data, up to the natural gauge
invariances. In planar domains, we refer to \cite{Nach} and
\cite{Bukh} for the recovery of isotropic conductivities and
Schr\"odinger potentials, respectively, from full boundary
data and to \cite{IUY} for both problems with local boundary
data.

In dimensions three and higher, the anisotropic Calder\'on
problem was solved in the real-analytic setting in
\cite{LU,LaU}; see also \cite{LLS}. Until recently, uniqueness results in the smooth setting
were largely confined to the recovery of the metric within
a fixed conformal class on conformally transversally
anisotropic manifolds under additional geometric assumptions
\cite{DKSU,DKLS,CFO}.  See also the seminal work \cite{SU}
in the conformally Euclidean case and \cite{DKNstackel}
for the case of three-dimensional conformally St\"ackel
manifolds. For important partial data results, see
\cite{BU,Isa,KSU} in Euclidean domains and \cite{KS} on
certain conformally transversally anisotropic manifolds.
We refer to \cite{DKN} for counterexamples to uniqueness
with H\"older continuous metrics, to \cite{DKNdis,DKNgauge}
for counterexamples with Dirichlet and Neumann data on
disjoint subsets of the boundary, and to \cite{Lin,MS,CKSU} for further results.

In a major breakthrough \cite{OAI}, the anisotropic
Calder\'on problem was resolved for arbitrary smooth Riemannian
metrics in dimensions three and higher, even in the case of
local boundary measurements. More precisely, it was shown that
on a fixed smooth compact connected manifold $M$ of dimension
$n\geq3$, the local Dirichlet-to-Neumann map of the
Laplace--Beltrami operator on an arbitrary nonempty open
subset $\Gamma$ of $\p M$ determines the metric up to a
diffeomorphism fixing $\Gamma$ pointwise. For a formalization
in Lean, see \cite[Section~3]{CO}.

In Theorem~\ref{thm_main}, we establish the simultaneous
recovery of the smooth Riemannian manifold $(M,g)$ and the
smooth complex-valued magnetic and electric potentials from
local Cauchy data, up to the natural gauge invariances.
When $M_1=M_2$, $\iota=\Id_\Gamma$ and $A_j=q_j=0$,
Corollary~\ref{cor_pure}(i) recovers the result of \cite{OAI}.

Of particular relevance to the present work is \cite{OAIunit},
where the simultaneous recovery of the metric and a unitary
connection from local boundary data was established for the
trivial Hermitian bundle of rank two over a fixed manifold.
Here we restrict our attention to the trivial complex line
bundle, allowing the connection to be nonunitary. For results
on the recovery of lower-order coefficients when the metric
is known, we refer to
\cite{DKSjUmag,KUmag,DKSU,CekicCTA,KUcta,Cekic} and the
references therein.

Injectivity of a nonlinear map need not imply injectivity of
its differential. For the isotropic problem, Calder\'on
\cite{Calderon} proved injectivity of the linearization at a
constant conductivity using harmonic exponentials. For the
anisotropic Calder\'on problem linearized at the Euclidean
metric with full boundary data, see \cite{Sha,CF}. In
Theorem~\ref{thm_tensor}, we characterize the $L^2$ kernel of
the linearization of the local Dirichlet-to-Neumann map for
the Laplace--Beltrami operator at an arbitrary smooth metric
in dimensions three and higher.

In dimensions two and higher, the linear spans of products
of harmonic functions and of scalar products of their gradients
are dense in $L^1$ on any bounded smooth domain in Euclidean
space by \cite{DKSjU} and \cite{KU}, respectively, even when
the Dirichlet data of both functions are supported in an
arbitrary prescribed nonempty open subset of the boundary. In dimensions three and higher, Corollary~\ref{cor_scalar}
gives the corresponding $L^2$ density result for scalar
products of gradients of harmonic functions on arbitrary
smooth compact connected Riemannian manifolds with boundary,
with the same support condition on the Dirichlet data. 

For results on the linearized Calder\'on problem with full
boundary data, see \cite{DKLLS,KLS} in transversally
anisotropic geometries and \cite{GST,LS} on certain
K\"ahler manifolds. For the corresponding local problem in
the analytic setting, see \cite{SjU} for the Schr\"odinger
equation in Euclidean domains and \cite{BLU} for more general
formally self-adjoint elliptic operators on Riemannian
manifolds.

In Theorem~\ref{thm_electric}, we prove that on any smooth
compact connected Riemannian manifold of dimension $n\geq2$
with smooth nonempty boundary, the linear span of products
of solutions of two possibly different magnetic Schr\"odinger
equations with Dirichlet data supported in an arbitrary
prescribed nonempty open subset of the boundary is dense
in $L^2$. We allow bounded complex-valued electric potentials
and make no spectral assumption.

We conclude this section by noting that Theorems~\ref{thm_main}, \ref{thm_tensor}, and \ref{thm_electric}
have been formalized in Lean 4 using Mathlib and Tau Ceti.
The \href{https://github.com/catalin-carstea/anisotropic-calderon-linearizations-lean}{companion repository}
contains the formal statements and machine-checked proofs, together with
examples showing how to apply each theorem and instructions for building
the development.

\subsection{Outline of the proofs}
We reduce all three problems to a single local theorem for
mixed Green kernels, Theorem~\ref{thm_local}. 
To prove this theorem, we adapt the
continuation argument developed in \cite{OAI,OAIunit}, with
several important simplifications discussed below.

We first attach a cap along an open subset of $\Gamma$ and
perturb the extended electric potentials in the interior of
the cap so that zero is not a Dirichlet eigenvalue of any of
the extended operators. 
In the nonlinear problem, boundary determination allows a common
extension, and the inclusion of the Cauchy data sets gives equality
of the Green functions in the cap. The inverse kernel $G_j$ of
$P_j=P_{g_j,A_j,q_j}$ relative to $dV_{g_j}$ is that of
$\A_j=J_jP_j$ relative to coordinate measure.

Consider first the metric problem. In harmonic coordinates on
$U$ about zero suppose that $g_1=g_2$ on one side $W$ of a smooth
hypersurface through zero and $G_1=G_2$ on $W^2$ off the diagonal
$\diag$. With $A_j=q_j=0$ in $U$ we have
\[
 D_j=J_jg_j^{-1},\qquad \p_iD_j^{ik}=0,\qquad
 B=\A_2-\A_1=-(D_2-D_1)^{ik}\p_{ik},
\]
where $\p_{ik}=\p_i\p_k$. Following \cite[(3.11)]{OAI}, define the mixed
Green kernel $F$ on the cross $(W\times U)\cup(U\times W)$ off $\diag$
by $F=G_1$ for $y\in W$ and $F=G_2$ for $x\in W$.
Then $\A_{1,x}F=\A_{2,y}^{\Lt}F=0$. Thus $H=G_1-F$ vanishes for
$y\in W$ and satisfies
\begin{equation}\label{kernel_eq}
       \A_{1,x}H=0,\qquad \A_{2,y}^{\Lt}H=B_y^\Lt G_1 .
\end{equation}
Here $\Lt$ denotes transposition relative to coordinate measure,
so $(JP)^\Lt=JP^\top$.

Both linearized problems lead to \eqref{kernel_eq}. For the
metric, $\A_1=\A_2$ and $B=-C^{ik}\p_{ik}$ with
$C=Jb(k-\mathcal L_Xg)$ for a suitable $X$. For the electric
potential, $B=Jf$ acts by multiplication and, for $x\in W$,
$H$ is the kernel of $G_1 f G_2$ relative to $dV_g$.
In all three cases we seek to prove that $B=0$ near zero.

If \eqref{kernel_eq} held across the diagonal, applying
$\A_{1,x}$ to the second equation would give $B_y^\Lt\Del=0$,
hence $B=0$. The difficulty is that continuation may introduce
terms supported on the diagonal. In the metric problem, continuation of $F$ to a punctured
neighborhood, possible for equal metrics by Corollary~\ref{cor_puncture},
would already force conformality. Otherwise Proposition~\ref{prop_punctured}
would extend $F$ across the diagonal, contradicting the singularity
of $G_1$ on $W^2$.

We therefore continue $H$ only down to a small distance $r(y)>0$
and cut it off near the diagonal. Write $K$ for the resulting
kernel and put $\RR_1=\A_{1,x}K$,
$\RR_2=\A_{2,y}^\Lt K-B_y^\Lt G_1$. Commutation gives
\begin{equation}\label{introcomm}
                  \A_1\RR_2-\RR_1\A_2=-B .
\end{equation}
This identity has two uses. First, it determines the moments of
the errors. In the pure and linearized metric problems,
$\RR_1^\Lt$ and $\RR_2$ annihilate affine functions in harmonic
coordinates, since their values on these functions are harmonic
and vanish on an open set. Subtracting the first order Taylor
polynomial from each test thus gains two powers of the distance
to the diagonal. Secondly, $K-G_1\RR_1$ solves both homogeneous
equations and vanishes for $y\in W$. Unique continuation gives
\begin{equation}\label{introgreen}
                            K=G_1\RR_1 .
\end{equation}
Thus the error on the inner annulus determines $H$ at larger distances.

A common conformal change makes a supporting hypersurface strictly
convex for the new metrics $\gamma_j$. Following \cite[(4.5)]{OAI},
we regularize a large power of the positive part of the shifted
signed distance to this surface, obtaining the radius $r_s$,
$0<s\leq1$, in \eqref{radius}. Put $h_j=r_s^{-2}\gamma_j$.
Negative curvature of $h_1$ gives convexity of
$\ell=d_{h_1}(x,y)$, which we use twice.

First, the second variation of $\ell$ permits continuation down
to $\ell=1/2$. We start with a ball and an annulus as in
\cite[Section~3]{OAI}. In Appendix~\ref{app_cross} we prove
extension from a cross by minimizing a quadratic functional in one
variable and interpolating in both. For the classical results on
separately analytic and separately harmonic functions see
\cite{Sic} and \cite{Zer}, respectively.

Continuation alone gives no uniform bound as $s\to0$.
For $g_j$-harmonic functions $u_j$ agreeing on $W$, the formula
in \cite[Proposition~4.3]{OAI} expresses $u_2(y)$ as the integral
of $u_1$ against a \emph{transfer density} on a geodesic sphere
about $y$. Under the coefficient bound in \cite[(4.10)]{OAI},
an expansion in spherical harmonics gives a uniform $L^2$ bound
for this density after localization in the center variable
\cite[Lemma~5.4]{OAI}. Exact reproduction of affine functions
then gives a gain of two powers of the radius in the $L^2$
estimate for $u_2-u_1$, see \cite[Lemma~6.1]{OAI}. In the pure
metric case we obtain this cancellation for the cutoff errors
directly from \eqref{introcomm}.

We use the convexity of $\ell$ a second time to estimate
$H$ directly by integration by parts on the product manifold.
The multiplier
\[
 X_\ell=\big(|d_y\ell|_{h_2}^2\nabla_{h_1,x}\ell,-\nabla_{h_2,y}\ell\big)
\]
is tangent to the level sets of $\ell$ since $|d_x\ell|_{h_1}=1$.
For equal metrics it moves both endpoints along the joining
geodesic at fixed distance. Integrating by parts with $X_\ell$
and a weighted difference of the two Laplacians gives the
Hessian of $\ell$. A second integration by parts, in $x$ alone, controls the
missing radial derivative. Neither requires Cauchy data on
$\ell=1$. We estimate the outer cutoff error by \eqref{introgreen}.

In the linearized problems we let $s\downarrow0$ in the moment
estimate of Lemma~\ref{lem_tests}. For the electric potential
we subtract only values, and the factor $r_s^{1/4}$ in
\eqref{A_def} suffices. In the nonlinear problem we take the
least $s$ for which the discrepancy $\J$ in \eqref{size}
satisfies $\J\leq r_s^{(n+1)/2}$. If $s>0$, equality holds
somewhere. For the pure metric problem the gain
$1+n/2>(n+1)/2$ gives a contradiction there, see
Remark~\ref{rem_real}.

In the magnetic case we normalize $\A_j$ to
$l_j\A_j(k_j\,\cdot)$ using nonvanishing forward and transpose
solutions $k_j,l_j$. The normalized operators and their transposes
annihilate constants. We take real parts of quotients of solutions
as coordinates, cf.\ \cite{LL,LLSconf} and \cite[Proposition~2.5, (2.8)]{OAIunit}.
To cancel the first moments we add a vector field $S$ to $\RR_1^\Lt$
and subtract a vector field $T$ from $\RR_2$. By \eqref{introcomm}
we now estimate $B+\A_1T+S^\Lt\A_2$. Its coefficients of $\p_i^3$
compare the fields, and the quadratic terms compare the principal
matrices. Since these matrices are real up to scalar factors, the
conformal Killing calculation of \cite[Lemma~6.5]{OAIunit} completes
the argument.

Let us emphasize the main simplification of the argument in
\cite{OAI,OAIunit}. The same convexity of the distance function
that permits continuation of the mixed Green kernel also yields,
by integration by parts on the product manifold, a direct $L^2$
estimate for $H$ near the diagonal. Together with the moment
identities for the cutoff errors, this allows us to dispense with
the construction and estimation of transfer densities on shrinking
spheres and the associated spherical harmonic analysis. The same
argument applies to both linearized problems.

\subsection{Organization of the paper}
Sections~\ref{sec_cross}--\ref{sec_diagonal} reduce the local
problem to the annulus estimate proved in Sections~\ref{sec_restrict}
and~\ref{sec_annulus}. Sections~\ref{sec_global}--\ref{sec_electric}
give the three global proofs, with the corollaries proved in
Sections~\ref{proof_cor_pure}, \ref{proof_cor_scalar} and~\ref{proof_cor_q},
respectively. Appendices~\ref{app_cross} and~\ref{app_jets} contain
the arguments on continuation and jets from \cite{OAI,OAIunit}
in the form needed here.

\section{A local inverse problem for mixed kernels}\label{sec_cross}
In Sections~\ref{sec_cross}--\ref{sec_annulus} we assume
$n\geq3$ in the two metric problems and $n\geq2$ in the
linearized electric potential problem. Let $U$ be a coordinate neighborhood of
zero and $W\subset U$ one side of a smooth hypersurface through zero.
We call points in $W$ exterior and $(W\times U)\cup(U\times W)$
the cross. We identify densities with their coefficients
relative to $\dd x$ and write $\Lt$ for the transpose in this measure.
Kernels act in the second variable. Put $D(g)=\sqrt{\det g}\,g^{-1}$
and let $G$ be a two-sided Green kernel for $\A_1$, so that
\[
 \A_{1,x}G=\A_{1,y}^{\Lt}G=\Del,\qquad
 \langle \Del,\Psi\rangle=\int\Psi(y,y)\dd y .
\]
We use kernels obtained from a Dirichlet inverse on a larger manifold, allowing
smooth nonvanishing multipliers on either side and changes of charts. On compactly
contained charts $G$ is bounded on $L^2$, $\A_1G=I$ locally on
compactly supported inputs and $G\A_1=I$ on $H_c^2$. A subscript
$c$ indicates compact support.

\begin{theorem}\label{thm_local}
Suppose on $((W\times U)\cup(U\times W))\setminus\diag$ that $H\in L^2_{\rm loc}$
vanishes for $y\in W$ and satisfies
\begin{equation}\label{H_eq}
              \A_{1,x}H=0,\qquad \A_{2,y}^\Lt H=B_y^\Lt G .
\end{equation}
In each of the following cases $B=0$ near zero.
\begin{enumerate}
\item[(i)] $n\geq3$, $B=\A_2-\A_1$, $\A_1=\A_2$ on $W$, and
\begin{equation}\label{balanced}
 \A_j=-\p_i(D_j^{ik}\p_k)+b_j^i\p_i,\qquad
 D_j=\omega_j D(g_j),\quad |\omega_j|=1,\quad \p_i b_j^i=0.
\end{equation}
All coefficients are smooth, $\omega_j(0)=1$, and $|H|\leq C|x-y|^{2-n}$ on the
cross near $(0,0)$. There are $n$-tuples $U_j,V_j$ of complex
solutions of the forward and transpose equations, respectively, with
\begin{equation}\label{frames}
 \begin{gathered}
 \A_j U_j=\A_j^\Lt V_j=0\quad\text{in }U,\qquad
 U_1=U_2,\quad V_1=V_2\quad\text{on }W,\\
 \Re U_j=x\quad\text{in }U,\qquad
 j^1_0 U_j=j^1_0 V_j=j^1_0 x .
 \end{gathered}
\end{equation}
Here the operators act componentwise, and $j^a_z$ denotes the
values of all derivatives through order $a$ at $z$, including
the function itself. We omit $z$ when it is understood. Both operators in
\eqref{balanced} and their transposes annihilate $1$.
\item[(ii)] $n\geq3$, $\A_1=\A_2=-\p_i(D(g)^{ik}\p_k)$ in harmonic coordinates for
$g$, $B=-C^{ik}\p_{ik}$ with $C$ a symmetric $L^2$ matrix density, zero on $W$ and
$\p_i C^{ik}=0$ in distributions.
\item[(iii)] $n\geq2$, $\A_j=JP_j$, where $P_j=P_{g,A_j,q_j}$
with $A_j,q_j$ as in Theorem~\ref{thm_electric} and
$J=\sqrt{\det g}$. Here $B$ is multiplication by $Jf$ with
$f\in L^2$, zero on $W$. Only the principal metrics need agree.
\end{enumerate}
\end{theorem}

In (ii) and (iii) set $g_1=g_2=g$ and $\omega_1=\omega_2=1$.
In each case dividing $\A_j$ or $\A_j^\Lt$ by $\omega_j J_j$
gives $-\Delta_{g_j}$ up to smooth first order terms and a
bounded potential. In (iii), for instance, writing $Zu=du(Z)$
for the action of a vector field, we obtain from \eqref{Schrodinger}
\[
 P_{g,A,q}=-\Delta_g+Z+Q,\quad Z=-2iA^\sharp,\quad
 Q=q-i\Div_g A^\sharp+\langle A,A\rangle_g .
\]
Conversely, any smooth complex vector field $Z$ and bounded
complex potential $Q$ arise in this way, since we can take
$A=\tfrac{i}{2} g(Z,\cdot)$ and solve for $q$.

In (i) the normalization \eqref{balanced} is obtained by dividing
the forward and transpose solutions by separate reference
solutions, see Section~\ref{sec_global}. In (ii) the choice of
the vector field $X$ in Section~\ref{sec_tensor} gives the
divergence condition, whence $B^\Lt=B=-\p_i(C^{ik}\p_k)$
on test functions. The divergence condition cannot be dropped.
Indeed, take $C=\eta D(g)$ with $\eta$ smooth, zero on $W$ and
nonzero arbitrarily close to zero. Then
$\p_i C^{ik}=D(g)^{ik}\p_i\eta$ in harmonic coordinates, while
$B=\eta\A_1$. Thus $B_y^\Lt G=\A_{1,y}^\Lt(\eta(y)G)$ and
$H(x,y)=\eta(y)G(x,y)$ satisfies \eqref{H_eq} off the diagonal
on the cross.

We prove Theorem~\ref{thm_local} in
Sections~\ref{sec_spheres}--\ref{sec_annulus}.

\subsection{Bounds for the Green kernel}
We recall a simple proof of the estimates we need, including
the case of a bounded potential in dimension two. For estimates
for real divergence form operators see \cite{GW}. Write
$\alpha=1$ if $n\geq3$ and $\alpha=1/2$ if $n=2$. On the product
of two balls of radius $d/10$ whose centers are distance $d$ apart,
\begin{equation}\label{Greenbounds}
 |G|+d|\p_{x,y}G|\leq C d^{2\alpha-n}.
\end{equation}
Here $\p_{x,y}$ denotes all first derivatives in $x$ and $y$.
For smooth coefficients the analogous bounds hold with $d^a|\p^aG|$ on the left.
Indeed the global inverse is bounded from $H^{-1}$ to $H^1_0$ by Fredholm theory and
elliptic regularity. By Sobolev embedding, restriction of $H^1_0$ to a ball of
radius $d$ has $L^2$ norm at most $C d^\alpha$ times the $H^1$ norm, using $L^4$ in
dimension two. This estimate and its dual give an $L^2$ operator
norm $O(d^{2\alpha})$ between the concentric balls of radius $d/5$.
Interior evaluation on the first $d/10$ ball costs $Cd^{-n/2}$.
By duality the resulting row lies in $L^2$ on the second larger
ball and solves the transpose equation there. Evaluation on
the smaller ball costs another $Cd^{-n/2}$. The same bounds hold
for scaled first derivatives by interior $W^{2,p}$ estimates and
iteration to $p>n$. To see that this representative gives the whole
kernel, partition a smaller coordinate cube into cubes of side
$\epsilon$. The inverse and integration against this kernel have
the same off-diagonal blocks, by testing in distinct open cubes.
Each diagonal block has norm $O(\epsilon^{2\alpha})$, by the
restriction estimate for the inverse and by Schur's test for
the kernel. Their difference has the same bound in operator norm.
Letting $\epsilon\to0$ proves the assertion.

\subsection{Continuation across a hypersurface}
We recall the criterion of \cite[Proposition~3.3]{OAI}.
Let $L_j$ be $-\Delta_{g_j}$ up to smooth complex first order
terms and bounded complex potentials. We call an $L^2_{\rm loc}$
function $F$ a joint solution if $L_{1,x}F=L_{2,y}F=0$.
Write $d_i,\nabla_i$ for the differential and gradient in the
$i$th factor, with norms and orthogonality taken in $g_i$.
On a smooth hypersurface $\rho(x,y)=0$ with $d_i\rho\ne0$ set
$a_i=\nabla_i\rho/|d_i\rho|^2$ and let $\mathcal Q$ be the Hessian
of $\rho$ for $g_1\oplus g_2$. We require that for all
$v_i\perp a_i$ with $|v_i|=|a_i|$,
\begin{equation}\label{mixedtest}
 \mathcal Q((a_1,-a_2),(a_1,-a_2))+\mathcal Q((v_1,v_2),(v_1,v_2))>0 .
\end{equation}
Both arguments are tangent to the hypersurface. Multiplying $\rho$
by a positive function preserves the sign. So do separate changes
$g_i\mapsto e^{2\varphi_i}g_i$, since $a_i,v_i$ are unchanged
and the Hessian corrections at them are $-d\varphi_i(a_i)$ and
$d\varphi_i(a_i)$, respectively.

\begin{proposition}\label{prop_germ}
Under \eqref{mixedtest} a joint solution given on $\{\rho>0\}$
near a point of the hypersurface extends through that point.
Only compact subsets of the open positive side are needed.
\end{proposition}

We give the proof in Appendix~\ref{app_cross}, where we also
recall unique continuation for a single equation and for the
elliptic sum $L_{1,x}+L_{2,y}$. The latter implies that two
joint solutions agreeing on a nonempty open subset of a
connected overlap agree throughout the overlap.

\subsection{The inhomogeneous equation}
On a product $U_x\times U_y$ we write
$H_x^aH_y^b=H^a(U_x;H^b(U_y))$, with $H^0=L^2$. We call the
product separated if the closures of the factors are disjoint.
On a small separated product solve $\A_{2,y}^\Lt L=B_y^\Lt G$ with
zero Dirichlet values in the second factor. First divide by
$\omega_2 J_2$. Coercivity of the
resulting form on small domains follows from Poincar\'e's inequality. For (ii) use
$B^\Lt=B=-C^{ik}\p_{ik}$. In (iii) the source is $J(y)f(y)G(x,y)$ and belongs to
$H_x^2L_y^2$ on smaller separated boxes by \eqref{Greenbounds} and the homogeneous
$x$ estimate. In every case the source is annihilated by $\A_{1,x}$ and thus
$\A_{1,x}L=0$ by uniqueness. Continue the joint solution $H-L$ using Proposition~\ref{prop_germ}
and add $L$ back. Differences of two such continuations solve both
homogeneous equations. On separated products we obtain
$H\in H^2_{x,\rm loc}H^2_{y,\rm loc}$ by interior regularity in
each variable. In (i) uniform $L^2$ bounds on $H$ and uniform smooth
bounds on the coefficients and source give uniform bounds for every
fixed derivative on smaller boxes. In (ii) and (iii) only finiteness
is needed.

\section{Moving geodesic spheres}\label{sec_spheres}

\subsection{Preparation by distance to the interface}
Denote by $d_{g_j}$ the distance for $g_j$ and by $\psi_0$
the signed $g_1$-distance to the interface, negative in $W$.
We first move both points across the interface at fixed separation.

\begin{lemma}\label{lem_preparation}
For each $A>1$ there is a neighborhood $U_A$ of zero on which
$H$ extends from the cross to
\begin{equation}\label{cone}
 \{(x,y)\in U_A^2:x\ne y,\quad \psi_0(y)<A d_{g_1}(x,y)\}.
\end{equation}
In case (i) $|\p^k H|\leq C_{A,k}d_{g_1}(x,y)^{2-n-k}$ there for each $k$. In (ii)
and (iii) we have the regularity at the end of
Section~\ref{sec_cross} on separated products.
\end{lemma}
We give the proof, following \cite[Section~3.5]{OAI}, in
Appendix~\ref{app_cross}. The assertion precedes the change
of coordinates and dilation below.

\subsection{Convexification}
The metrics agree at zero. In (i) this follows by continuity
from $W$, since $\omega_j(0)=1$ and $D(g)$ determines $g$ for
$n\geq3$. By a common linear change of coordinates take
$g_j(0)=I$, with $W$ below a graph tangent to $x^n=0$. In (i)
transform the solution components accordingly and the operators
as densities. For a small $\lambda>0$ use
\begin{equation}\label{dilation}
 g_{j,\lambda}(x)=g_j(\lambda x),\qquad
 (G,H)_\lambda(x,y)=\lambda^{n-2}(G,H)(\lambda x,\lambda y).
\end{equation}
For the magnetic equation the rescaled potentials are
$\lambda A_j(\lambda x)$ and $\lambda^2 q_j(\lambda x)$.
An order $a$ coefficient in a second order equation is multiplied by $\lambda^{2-a}$
after composition with $\lambda x$. Thus \eqref{H_eq} is unchanged in form. In (i)
divide the dilated $U_j,V_j$ by $\lambda$ so both tend smoothly to $x$. Thus
$\omega_j\to1$ and $g_j\to I$. We use the same letters for the
dilated objects, including $W$. In (ii) and (iii) fix the dilation after
the geometric choices. In particular the constant in \eqref{Greenbounds} for $n=2$
may depend on it.

We change only the geometry used for continuation and estimation. For fixed small $\epsilon>0$ put
\begin{equation}\label{convexification}
 \phi=\epsilon x^n,\qquad \gamma_j=e^{-2\phi}g_j,\qquad g=\gamma_1 .
\end{equation}
From now through Section~\ref{sec_annulus}, $g$ without a subscript
denotes the auxiliary metric $\gamma_1$. We leave the operators,
solutions and coordinates unchanged. With $x'=(x^1,\ldots,x^{n-1})$,
take the surface $x^n=-\delta_0|x'|^2$, where $0<\delta_0\ll\epsilon$.
Its lower side and the surface except for zero lie in $W$ for small
$\lambda$. Let $\nu$ be the downward $g_j$-unit normal and
$g_{j,\top}$ the induced metric. The second fundamental form
$\mathrm{II}_j(X,Y)=g_j(\nabla_X^{g_j}\nu,Y)$ changes to
$e^{-\phi}(\mathrm{II}_j-(\nu\phi)g_{j,\top})$ under
\eqref{convexification}. Since $\mathrm{II}_j=O(\lambda+\delta_0)$
and $-\nu\phi\geq\epsilon/2$, both the
supporting surface and the original interface become strictly convex.

Let $\psi$ be signed $g$-distance to this surface, positive above
it, and extend coordinates $z'$ on the surface by normal transport.
In a fixed small collar, for some uniform $c_*>0$,
\begin{equation}\label{convex}
 |d\psi|_g=1,\qquad \Hess_g\psi\leq-c_*(g-d\psi\otimes d\psi).
\end{equation}
In particular the trace on every two-plane is at most $-c_*$.
For $R_0$ small and then $t_0>0$ sufficiently small put
\[
 Y=\{|z'|\leq R_0,\ |\psi|\leq3t_0\},\qquad t=\psi-t_0 ,
\]
where $Y$ and its dilates are taken in $(z',\psi)$ coordinates.
On $|z'|\geq R_0/2$
the supporting surface lies a fixed distance into $W$. Thus
$Y\setminus\tfrac12Y\subset W\cup\{t>t_0/2\}$.
Fix a connected open neighborhood $Y_0\Subset Y^\circ$ of $\tfrac12Y$
and $0\leq\chi\leq1$ in $C_c^\infty(Y^\circ)$ equal to one near
$\overline Y_0$, fixed in collar coordinates.
Choose $R>0$ so small that the $2R$-neighborhoods of $Y$, $Y_0$
and some ball in $Y_0\cap W$ lie in the chart, $\{\chi=1\}$ and
$W$, respectively, with $2R$ below a common normal radius.
These choices are uniform by smooth convergence in collar coordinates.

We choose $m$ even and large after $R$, with
$m>\max\{27,2n+10\}$, then $A$ in Lemma~\ref{lem_preparation},
and finally $\lambda$ small. The constants $C_0$ are independent
of $m,A,\lambda,s$. The constants $C_m$ may depend on $m,A$
and, in cases (ii) and (iii), also on the fixed dilation and
the kernel $H$, but are independent of $s$. We write $a\lesssim b$
if $a\leq Cb$ for a uniform constant and $a\asymp b$ if also
$b\lesssim a$.

\subsection{The radius as a function of signed distance}
We regularize $t_+=\max\{t,0\}$ as in \cite[(4.5)]{OAI}. The
concavity of its logarithm will give the curvature bound below.
For $0<s\leq1$ and a large even integer $m$ let
\begin{equation}\label{radius}
         w_s(t)=s\log(1+e^{t/s}),\qquad r_s=w_s^m .
\end{equation}
Then $\p_s w_s>0$ and $w_s\downarrow t_+$ as $s\downarrow0$.
We take $|t|<1/16$, so $1/2<w_1<3/4$. Write $w=w_s$, $r=r_s$,
$\varrho=\log r$ and $\beta=\p_t\varrho=|d\varrho|_g$. We also
write $r_s(y)=r_s(t(y))$ and similarly for $w_s$ and $\beta$. Since
\[
        \beta=m\,\frac{1-e^{-w/s}}{w}\asymp\frac{m}{s+w},
\]
we have $\p_t\beta\leq0$ and $\beta\geq cm$. Thus for any
orthonormal pair $e_1,e_2$, by \eqref{convex},
\begin{equation}\label{radius_bounds}
 \sum_{i=1}^2\Hess_g \varrho(e_i,e_i)\leq-c_*\beta,\qquad
 |\p^j \varrho|\leq C_j\beta^j\quad (j\geq1).
\end{equation}
For the second bound write $v=t/s$. For $v\leq1$,
$\log\log(1+e^v)=v+F(e^v)$ with $F$ smooth on $[0,e]$.
For $v\geq1$, writing $\log(1+e^v)=v+\log(1+e^{-v})$ gives
$\p_v^j\log\log(1+e^v)=O(v^{-j})$. Since $\beta\leq m/w$
and $w<3/4$, for fixed $\gamma>0$ and $k\geq0$ we have
\begin{equation}\label{radius_small}
 |d r^{1/m}|\leq1,\qquad
 \sup_{s,Y} r^\gamma\beta^k\longrightarrow0
                         \qquad (m\to\infty).
\end{equation}
In particular $|dr|\leq1/6$ for large $m$. These bounds hold on
a slightly larger collar, so $|r(x)-r(y)|\leq d_g(x,y)/6$ for
$x,y\in Y$ with $d_g(x,y)<2R$, on decreasing $R$ at the outset.

\subsection{Where to stop the continuation}
We will require
\begin{equation}\label{metricbound}
 |j^1(\gamma_2^{-1}-\gamma_1^{-1})|\leq C_0r_s^2\quad\text{in }Y.
\end{equation}
This is automatic in (ii) and (iii). In (i) put
\begin{equation}\label{size}
 C=D_2-D_1,\qquad
 \J=|j^1 C|+|j^3(U_2-U_1)|+|j^3(V_2-V_1)|.
\end{equation}
Two observations explain this choice. First, $\omega_j=\tr D_j/|\tr D_j|$, so $D_j$
determines $D(g_j)$ and hence $g_j$ smoothly since $n\geq3$. Secondly the first
order coefficients of $\A_j$ in nondivergence form are determined by $D_j$ and the
second jets of $U_j$. Indeed $\A_j U_j=0$ and the Jacobian of $U_j$ is uniformly
invertible. The same holds for $\A_j^\Lt$ using $V_j$. There are no constant terms.
Thus the coefficients of $B,B^\Lt$ are $O(\J)$, without differentiating the drift.

Set $p=(n+1)/2$ and extend \eqref{radius} to $s=0$ by
$r_0=t_+^m$. Take
\begin{equation}\label{scalechoice}
 s_\lambda=\min\{s\in[0,1]:\J\leq r_s^p\ \text{in }Y\}.
\end{equation}
The minimum exists for small dilations and tends to zero, since $\J$ tends to zero
uniformly. If it is zero, $B=0$ near zero. Otherwise $s=s_\lambda$ satisfies
\begin{equation}\label{contact}
 \J\leq r_s^p\quad\text{in }Y,\qquad
 \J(y_*)=r_s(y_*)^p\quad\text{at some }y_*\in Y .
\end{equation}
Then \eqref{metricbound} holds since $p\geq2$. Also $w_s(y_*)\to0$. Since $y_*$ is
not exterior and $t(y_*)\leq w_s(y_*)$, we have $y_*\in\tfrac12Y$ for small
dilations.
\subsection{The distance function}
Put
\[
 h_j=r^{-2}\gamma_j,\qquad h=h_1,\qquad \ell=d_h(x,y),\qquad
 \delta=r(y)\beta(y).
\]
For a $g$-orthonormal pair $e_1,e_2$ spanning a plane $E$,
the formula for sectional curvature under a conformal change gives
\begin{equation}\label{curvature}
 r^{-2}\sec_h(E)=\sec_g(E)+\sum_{i=1}^2\Hess_g \varrho(e_i,e_i)
       -|\Pi_{E^\perp}\nabla_g \varrho|^2\leq -c\beta .
\end{equation}
Here $\Pi_{E^\perp}$ is the $g$-orthogonal projection onto $E^\perp$
and $c>0$ is independent of $m,s$ and the dilation.

We shall use $\ell$ for $y\in Y$ and $0<d_g(x,y)\leq 10z(y)$, where
                    $z=r^{1/18}$.
The two properties needed here and in Section~\ref{sec_restrict}
are $r/z=o(1)$ and $z\beta^{3/2}=o(1)$. Both follow from
\eqref{radius_small}. Indeed,
$z\beta^{3/2}\leq m^{3/2}(3/4)^{m/18-3/2}$ since $m>27$.
The choice of the power $1/18$ will be explained by the estimate
of the cutoff error in Section~\ref{sec_annulus}.
At a fixed $y$ take coordinates $\beta(y)(\,\cdot-y)$ and multiply
$h_j$ by the constant $\delta^2$. On a ball of fixed small radius
these metrics are uniformly elliptic with all fixed derivatives
bounded by \eqref{radius_bounds}. Indeed $\beta$ is comparable to
$\beta(y)$ there since $|d(1/\beta)|\leq C_0$, and $r$ is comparable
to $r(y)$ by integration. The straight segment has rescaled length
$o(1)$ since $\beta(y)d_g(x,y)\leq 10\beta(y)z(y)=o(1)$, whereas a
curve leaving the ball has length bounded below. Thus we are within a common normal radius and
normal coordinates give
\begin{equation}\label{short}
 \ell=(1+o(1))d_g(x,y)/r(y),\qquad
 |\nabla^k\ell|_{h\oplus h}\leq C_k\ell^{1-k},\quad k\geq1 .
\end{equation}
Here $\nabla^k$ is the $k$th covariant derivative for $h\oplus h$.
The $o(1)$ is uniform in $s$ and the small dilation as $m\to\infty$.

Identify the endpoint spaces by $h$-parallel translation and
denote by $U^\perp$ the component normal to the joining geodesic.
Then
\begin{equation}\label{index}
 \ell\,\Hess_{h\oplus h}\ell((U,V),(U,V))
 \geq c\left(|U^\perp-V^\perp|^2+
   \ell^2r^2\beta(|U^\perp|^2+|V^\perp|^2)\right),
\end{equation}
where the norms are in $h$ and $r,\beta$ are evaluated at $y$.
Indeed by the second variation of length and \eqref{curvature}
the left hand side is bounded below by
\[
 \int_0^1\big(|\mathcal Y'|^2+c\ell^2r^2\beta|\mathcal Y|^2\big)\dd t
\]
for the normal Jacobi field $\mathcal Y$ with endpoints
$V^\perp,U^\perp$ along the constant speed geodesic from $y$
to $x$ on $[0,1]$. The prime denotes covariant differentiation.
Here the curvature bound applies along the whole segment since
$r$ and $\beta$ are comparable to their values at $y$. In a
parallel frame we have
\[
 |\mathcal Y(1)-\mathcal Y(0)|^2\leq\int_0^1|\mathcal Y'|^2\dd t,\qquad
 |\mathcal Y(1)|^2+|\mathcal Y(0)|^2\leq4\int_0^1(|\mathcal Y|^2+|\mathcal Y'|^2)\dd t .
\]
Since $\ell^2 r^2\beta\leq1$, this proves \eqref{index}.

We record also the error made by changing the metric at the
second endpoint. Put $D=h_2^{-1}-h^{-1}$ there. In the $h$ norm,
\begin{equation}\label{metricerror}
 |D|\leq C_0r^2,\qquad
 |\nabla^hD|+|\nabla^{h_2}-\nabla^h|\leq C_0r^3(1+\beta).
\end{equation}
Indeed $D=r^2(\gamma_2^{-1}-\gamma_1^{-1})$. Use
\eqref{metricbound} and the formula for the conformal connection,
or differentiate $D$ and use metric compatibility. These estimates
hold also for $r=r_\sigma$, $\sigma\geq s$, since $r_\sigma\geq r_s$.

\begin{proposition}\label{prop_spheres}
Fix $R$ small, then $m$ large and finally $\lambda$ small.
In (i) let $s=s_\lambda>0$ be as in \eqref{scalechoice} and in
(ii) and (iii) let $0<s\leq1$ be arbitrary. Put $d_*=(t_0/2)^m/4$. Then $H$
extends to a neighborhood of
\begin{equation}\label{spheres}
 \{(x,y):y\in Y,\quad \min\{d_*,2r_s(y)/3\}\leq d_g(x,y)\leq 2R\}.
\end{equation}
The part where $d_g\geq d_*$ is covered by
Lemma~\ref{lem_preparation}. For exterior centers $H=0$.
\end{proposition}
\begin{proof}
Decrease $\sigma$ from $1$ to $s$ and take the surfaces
\begin{equation}\label{rho}
       d_{r_\sigma^{-2}g}(x,y)=1/2,\qquad y\in Y .
\end{equation}
Write $r=r_\sigma$ and $z=r_\sigma(y)^{1/18}$. By conformal
invariance we may check
\eqref{mixedtest} for $h,h_2$ with defining function
$\ell-1/2$. Take the two pairs in that test for $h,h_2$,
but first evaluate $\Hess_{h\oplus h}\ell$ on them.
By \eqref{index} the first contribution is nonnegative.
In the second, $v_1$ is an $h$-unit vector normal to the
geodesic since $|d_x\ell|_h=1$. Thus the term $|v_1^\perp|_h^2$
alone gives a lower bound $cr^2\beta$, independently of $v_2$.
The second components have bounded $h$-length by \eqref{metricerror},
so changing the connection in the second factor costs
$O(r^3(1+\beta))=o(r^2\beta)$. This proves strictness.

On each $g$-ray $x=\exp_y^g(\tau\omega)$, $|\omega|_g=1$, $0<\tau\leq2R$,
the surface \eqref{rho} is a graph
$\tau=\tau_\sigma(y,\omega)=(1/2+o(1))r_\sigma(y)$. Indeed, for
$0<\tau\leq10z$ the rescaling in \eqref{short} gives
$\p_\tau\ell=(1+o(1))/r_\sigma(y)$. Any curve from $y$ leaving
$B_g(y,10z)$ already has $h$-length greater than $1/2$ at its
first exit by \eqref{short}. At fixed endpoints the first
variation of length gives
\[
 \p_\sigma\ell=-\int_0^\ell\p_\sigma\log r_\sigma(\gamma(t))\dd t<0
\]
along the unit speed $h$-geodesic $\gamma$. Hence
$\p_\sigma \tau_\sigma>0$. We have $\tau_\sigma>d_*$ both at $\sigma=1$
and for $t\geq t_0/2$ since $w_1>1/2$ and $w_\sigma\geq t$.
Here we take $m$ large enough that $10\sup_Y r_1^{1/18}<R/4$.

Returning to the original chart, the positive depth of every
center in $Y$ is at most $C_0\lambda$ and the original distance
between the points is at least $c_0\lambda d_g(x,y)$ for $y\in Y$,
$d_g(x,y)\leq2R$. Choose $A>2C_0/(c_0d_*)$ and then $\lambda$
sufficiently small in \eqref{cone}. Prescribe the solution for
these pairs with $d_g(x,y)>d_*/2$ and on the original cross.
This includes a neighborhood
of the starting face and of the part where $t\geq t_0/2$. On the
remaining lateral faces the center is exterior. For fixed $y$,
moving $x$ radially outwards preserves the cross. Indeed, for
$t_0,R$ small, short rays from nonexterior centers stay in the
collar of the original interface. Its signed $g$-distance is
concave along these rays by strict convexity, so once a ray enters
$W$ it stays there. For fixed $s>0$ the band
$y\in Y$, $|\omega|_g=1$, $s\leq\sigma\leq1$ is compact.
Remark~\ref{rem_band} in these variables gives the assertion, subtracting
the inhomogeneous term as in
Section~\ref{sec_cross}. We need no uniform bound on the number
of steps as $s\to0$.
\end{proof}

In (ii) and (iii) the continuations for different $s$ agree where
the regions in \eqref{spheres} overlap. Indeed, every point of the intersection can
be joined to the region of fixed separation along a ray, and the
difference is a joint solution. Hence for a fixed dilation we
obtain a single continuation on
\begin{equation}\label{uniontube}
 \{(x,y):y\in Y^\circ,\quad
       \min\{d_*,2t_+^m/3\}<d_g(x,y)<2R\}.
\end{equation}

\section{Recovery of the coefficients in Theorem~\ref{thm_local}}\label{sec_diagonal}
Write $d=d_g(x,y)$. In expressions involving both $x$ and $y$,
$r=r_s$, $\beta$ and $z$ are evaluated at $y$ unless otherwise
indicated. Let $\theta=\theta_0(d/r)$, where $\theta_0$ is
smooth, zero below 2 and one above 3. On the tube
$\mathcal T=\{(x,y): y\in Y^\circ,\ d_g(x,y)<R\}$ set
\begin{equation}\label{errors}
 K=\theta H,\qquad \RR_1=\A_{1,x}K,\qquad
 \RR_2=\A_{2,y}^\Lt K-B_y^\Lt G .
\end{equation}
Extend $K$ by zero towards the diagonal. Both errors vanish for exterior centers and
are supported on $d\leq3r$. Away from the outer boundary of the tube we have
\begin{equation}\label{commutators}
 \RR_1=[\A_{1,x},\theta]H,\qquad
 \RR_2=[\A_{2,y}^\Lt,\theta]H-(1-\theta)B_y^\Lt G .
\end{equation}
Here $[P,Q]=PQ-QP$. In particular $\RR_1$ belongs to $L^2$
for fixed $s>0$. The last term is defined by
transposition, moving $B_y$ onto the product of $1-\theta$ and the test. No
derivative falls on a rough coefficient in case (ii) or (iii).

\subsection{A representation by the inner error}
For a kernel $K$ we write $(K\varphi)(x)=\int K(x,y)\varphi(y)\dd y$,
interpreted distributionally when necessary. Only the errors in
\eqref{errors} are extended by zero in $x$ beyond the tube into
the larger chart.

\begin{lemma}\label{inner}
We have
\begin{equation}\label{commutation}
 \A_1\RR_2-\RR_1\A_2=-B,\qquad K=G\RR_1 \quad\text{on the tube}.
\end{equation}
The first identity is valid for the extended errors, with inputs supported in $Y^\circ$.
\end{lemma}
\begin{proof}
For fixed $s>0$, $K\in H^2_{x,\rm loc}H^2_{y,\rm loc}$ since
$K$ vanishes near the diagonal. Thus $\A_{1,x}$ and $\A_{2,y}^\Lt$
commute on $K$ even in (iii), as is seen on product tests. Also
$\A_{1,x}B_y^\Lt G=B_y^\Lt\Del$ since $B\varphi\in L^2_c$ and
$\A_1G(B\varphi)=B\varphi$ for every test $\varphi$. This proves
the first identity, which extends by zero in $x$ by the support
of the errors.

To justify multiplication on the left by $G$, fix $\varphi\in C_c^\infty(Y^\circ)$.
By \eqref{commutators}, $\RR_2\varphi\in L^2_c$. Indeed the commutator term is
separated and
$|B_y((1-\theta)\varphi)|\leq C_{s,\varphi} m_0(y)$ for some $m_0\in L^2$. The bound
\eqref{Greenbounds} and Young's inequality apply. Now
\[
 \A_1(\RR_2\varphi)=\RR_1(\A_2\varphi)-B\varphi\in L^2_c .
\]
Interior regularity gives $\RR_2\varphi\in H^2_c$. Thus
$G\A_1(\RR_2\varphi)=\RR_2\varphi$. We obtain
\[
 (G\RR_1)\A_2=\RR_2+GB,\qquad \A_1(G\RR_1)=\RR_1.
\]
On $\mathcal T$ the difference $K-G\RR_1$ is locally in $L^2$
by the $L^2$ bound for $G$ in the first variable. It is a joint
solution across the diagonal and vanishes for exterior $y$.
The tube is connected since each fiber $B_g(y,R)$ contracts
radially to $y$ and $Y^\circ$ is connected. Unique continuation
for the elliptic sum, after division by the two principal factors,
gives \eqref{commutation}.
\end{proof}

\subsection{The moments}
Let $v$ solve $\A_1^\Lt v=0$ and $u$ solve $\A_2 u=0$ in a fixed neighborhood of the
collar. The first equality of \eqref{commutation} gives
\begin{equation}\label{mass}
 \A_2^\Lt(\RR_1^\Lt v)=B^\Lt v,\qquad
 \A_1(\RR_2 u)=-Bu
\end{equation}
on $Y^\circ$ and $Y_0$, respectively. Indeed, test the commuted
identity on the left by $v$ or on the right by $u$, using cutoffs
equal to one on the relevant error supports. For the second
identity this is possible since $\operatorname{dist}(Y_0,\p Y)>2R$
and $3\sup r<R/2$. We have $\RR_1^\Lt v=0$ for exterior
centers and $\RR_2 u=0$ on the ball whose $2R$-neighborhood is exterior.

In (iii) local solutions belong to $W^{2,p}$ for all finite $p$. One may use such
tests in \eqref{mass} by approximation. For the first identity use $\RR_2\varphi\in
H_c^2$ as above. For the second, $\RR_2 u$ is in $L^2_{\rm loc}$ by the separated
commutator and the integral bound with $|fu|$ in place of $m_0$. Approximate $u$ in
$W^{2,p}$, $p>n$, and use $\RR_1\in L^2$. Both moments belong to $H^2_{\rm loc}$ by
\eqref{mass} and depend only on the solutions, independently of $s$, by unique
continuation.

In (i) and (ii) we have
\begin{equation}\label{affine_moment}
 \RR_1^\Lt 1=\RR_2 1=0,\qquad
 \RR_1^\Lt V_1=V_1-V_2,\qquad \RR_2 U_2=U_2-U_1,
\end{equation}
where $U_j=V_j=x$ in (ii). Indeed these right sides solve the equations in
\eqref{mass} and agree on the known side. In (iii) choose nonvanishing $v,u$ as
above and put
\begin{equation}\label{electric_mom}
 a=\frac{\RR_1^\Lt v}{v},\qquad b=\frac{\RR_2 u}{u}.
\end{equation}
Such solutions exist by solving on a fixed dilated ball with boundary value one. The
operators after dividing by the density tend to $-\Delta$ from $W^{2,p}\cap
W^{1,p}_0$ to $L^p$ as $\lambda\to0$. For $p>n$ the solutions
tend to one in $C^1$. Since $1/v,1/u\in W^{2,p}_{\rm loc}$, the
product rule and $H^1\hookrightarrow L^{2p/(p-2)}$ give
$a,b\in H^2_{\rm loc}$ on their respective domains.

\subsection{An estimate on the inner annulus}
Set
\[
 M(y)^2=r^{-2}\int_{2r<d<3r}|H(x,y)|^2\dd x .
\]
For (ii) set $\J=|C|$. Define
\begin{equation}\label{A_def}
 A_s^2=1+
 \begin{cases}
 \displaystyle\int_Y r^{-n}\J^2\dd y &\text{in (i), (ii)},\\[4pt]
 \displaystyle\int_{\supp\chi}r^{-n+1/4}(|a|^2+|f|^2)\dd y
      &\text{in (iii)}.
 \end{cases}
\end{equation}
\begin{proposition}\label{prop_trace}
With the choices in Proposition~\ref{prop_spheres}, we have
\begin{equation}\label{annulus_est}
                    \|\chi M\|_{L^2(Y)}\leq C_m A_s .
\end{equation}
Here $C_m$ is independent of $s$ and, in (i), of the small dilation.
\end{proposition}
We defer the proof to Sections~\ref{sec_restrict} and \ref{sec_annulus}. The
significance of the gain $1/4$ is that in (iii) we will only subtract values in the
following test.

\subsection{Subtracting the moments}
In the linearized metric problem the errors annihilate affine
functions. We first reduce the other two cases to a similar
cancellation. In (i) put $TF=dF(X)$ and $SF=dF(Y')$, where
the complex vector fields $X,Y'$ are defined by
\[
       TU_2=U_2-U_1,\qquad SV_1=V_2-V_1.
\]
The Jacobians of $U_2,V_1$ tend to the identity. In (ii) put
$S=T=0$. In (iii) let $T$ be multiplication by $b$ and $S$
multiplication by $-a$. By \eqref{affine_moment} and \eqref{electric_mom},
$\RR_1^\Lt+S$ and $\RR_2-T$ annihilate, respectively,
\[
 \begin{cases}
 (1,V_1),\ (1,U_2)&\text{in (i) and (ii)},\\
 v,\ u&\text{in (iii)} .
 \end{cases}
\]
Thus on $Y_0$ we have by \eqref{commutation}
\begin{equation}\label{effective}
 \E:=B+\A_1 T+S^\Lt\A_2
       =(\RR_1+S^\Lt)\A_2-\A_1(\RR_2-T).
\end{equation}
We shall estimate the right hand side and read off the coefficients
on the left. Let $l$ be the order of the jet to be subtracted,
so $l=1$ in (i), (ii) and $l=0$ in (iii).

\begin{lemma}\label{lem_tests}
Write $\E=\sum_{|\gamma|\leq3}e_\gamma\p^\gamma$, where
$\gamma$ is a multi-index and $e_\gamma$ is a distribution.
For every $\varphi\in C_c^\infty(Y_0)$ and $r_\varphi=\sup_{\supp\varphi} r$,
\begin{equation}\label{quadratic}
          |\langle e_\gamma,\varphi\rangle|
           \leq C_m r_\varphi^{n/2+l} A_s\|\varphi\|_{C^2}.
\end{equation}
\end{lemma}
\begin{proof}
It suffices to prove the bound for $\E F$ with $F$ a monomial
of degree at most three. Indeed, by expanding $(x-z)^\gamma$,
\[
 \gamma!\, e_\gamma(z)=
 \sum_{\nu\leq\gamma}\binom{\gamma}{\nu}(-z)^{\gamma-\nu}
                         (\E x^\nu)(z).
\]
This polynomial identity holds in distributions. Multiplication
by the coordinate polynomials preserves support and changes the
$C^2$ bound by a fixed factor. In (i) and (ii) let $I_z^V\varphi$
be the linear combination of $1$ and the components of $V_1$ matching
the value and differential of $\varphi$ at $z$. Define $I_z^U F$ using $(1,U_2)$. In
(iii) put
\[
 I_z^V\varphi(x)=\varphi(z)v(x)/v(z),\qquad
 I_z^U F(y)=F(z)u(y)/u(z).
\]
In the first term on the right of \eqref{effective} subtract
$I_y^V\varphi$ from $\varphi$, and in the second subtract $I_x^U F$
from $F$. Both interpolants are finite sums of products of a
function of $x$ and a function of $y$, so the cancellations
above apply term by term. The terms involving $S^\Lt$ and $T$ in \eqref{effective}
give zero, since $S$ acts on the first remainder in $x$ and
$T$ on the second in $y$, and the corresponding jets through
order $l$ vanish on the diagonal. 
We obtain
\begin{align*}
 \langle\E F,\varphi\rangle
 &=\langle\RR_1,(\A_2 F)(y)(\varphi(x)-I_y^V\varphi(x))\rangle\\
 &\quad-\langle\RR_2,(\A_1^\Lt\varphi)(x)(F(y)-I_x^U F(y))\rangle .
\end{align*}
Here we cut off $F$ away from the error supports over $\supp\varphi$.
In (iii) the second pairing is well defined even though
$\A_1^\Lt\varphi$ need only be bounded. Indeed its separated
part is in $L^2$ and the remaining kernel is
$-(1-\theta)J(y)f(y)G(x,y)$, which is locally integrable.

In the variable of interpolation both remainders and their first derivatives on the
annulus are bounded by $C_F r^{1+l-j}\|\varphi\|_{C^2}$ for $j=0,1$, including the
factors in the other variable. Move the commutators in \eqref{commutators} onto
these functions. Their first and zeroth order coefficients are
$O(r^{-1})$ and $O(r^{-2})$, respectively, since $|\p^j\log r|\lesssim\beta^j$
for $j=1,2$ and $r\beta=o(1)$. Using the definition of $M$ and the Cauchy--Schwarz inequality in
$x$, we bound the contribution of the commutators by
\[
 C_F\|\varphi\|_{C^2}\int_{\{\chi=1,\ r\leq2r_\varphi\}} r^{n/2+l}M(y)\dd y .
\]
Indeed either $x$ or $y$ belongs to $\supp\varphi$, and $r(y)\leq r_\varphi+d/6$ in the
former case. No derivative falls on the factor in the other variable.

For the remaining term of $\RR_2$ move $B_y$ onto the product containing $1-\theta$.
In (i) and (ii) the bounds above extend to $j=2$, and $\int_{d\leq3r}|G|\dd
x\lesssim r^2$. Thus this term is bounded by
\[
 C_F\|\varphi\|_{C^2}\int_{\{\chi=1,\ r\leq2r_\varphi\}}r^2\J\dd y .
\] In (iii) there is no differentiation and the corresponding bound uses
$r^{1+2\alpha}|f|$ by \eqref{Greenbounds}. Apply Cauchy--Schwarz, \eqref{A_def} and
\eqref{annulus_est}. This proves the assertion.
\end{proof}

\subsection{The two linearized problems}
Fix the dilation. In \eqref{A_def} the functions under the
integrals vanish for $\psi<0$ and are independent of $s$ apart
from the weights, by \eqref{mass} and unique continuation.
Write $\mu=n$ in (ii) and $\mu=n-1/4$ in (iii). We need
$(n+2l)t_*>\mu t_0$ with $t_*<t_0$. Since $l=0$ in (iii),
it is precisely the gain $1/4$ that leaves room to choose
\[
               (1-1/(4n))t_0<t_*<t_0 .
\]
This choice works also in (ii), where $l=1$. Take a connected
neighborhood $V\Subset Y_0$ of zero with $\psi<t_0-t_*$.
Then $t<-t_*$ in $V$ and $t\geq-t_0$ on the supports in
\eqref{A_def}. Hence
\[
 (\sup_V r_s)^{n+2l}A_s^2\leq
 C_m r_s(-t_*)^{n+2l}\big(1+r_s(-t_0)^{-\mu}\big)\longrightarrow0
\]
as $s\downarrow0$, since $r_s(-L)\sim s^m e^{-mL/s}$ for $L>0$.
By Lemma~\ref{lem_tests} all coefficients of $\E$ vanish on $V$.

In (ii), $\E=B=-C^{ik}\p_{ik}$, whence $C=0$. In (iii) the
original metrics satisfy $g_1=g_2$. Dividing by their volume
density gives
\[
             fF+P_1(bF)-aP_2 F=0
\]
for every smooth $F$. The second order terms give $b=a$. The
first order terms now reduce to
$-2\langle da+ia(A_1-A_2),dF\rangle_{g_1}$, whence
\[
                   d_{A_1-A_2}a=da+ia(A_1-A_2)=0 .
\]
This equation implies $a\in C^\infty(V)$ by iteration. Since
$a=0$ on $V\cap W$, integration along paths gives $a=0$ in $V$.
Taking $F=1$ now gives $f=0$.

\begin{remark}
In both linearized problems the continued kernel is locally
integrable across the diagonal before we conclude that the
coefficient vanishes. Indeed, shrink $V$ if necessary so that
the continuations cover the punctured product and agree there.
Cauchy--Schwarz and \eqref{annulus_est} give
\[
 \int_V\int_{2r_s<d<3r_s}|H|\dd x\dd y
 \leq C_m(\sup_V r_s)^{1+n/2} A_s\leq C_m e^{-c_m/s},
\]
by the preceding choice of $t_*$. Integrate over $0<s<1$ with
respect to $\dd s/s^2$. Since $0<s^2\p_s\log r_s\leq
m(s+|t|)\leq 2m$ on $V$, the set of $s$ for which $2r_s<d<3r_s$
has $\dd s/s^2$-measure at least $\log(3/2)/(2m)$ for every
sufficiently small $d>0$. The assertion follows by Tonelli's theorem.
\end{remark}

\subsection{The point of contact}
We return to (i). Recall that $m$ is even and $m/2>n+5$. Suppose
\eqref{contact} holds with $s=s_\lambda>0$ along a sequence
$\lambda\to0$. Then $A_s$ is bounded since $2p=n+1$. In this
subsection jets without a base point are taken at $y_*$ and
little $o$ refers to $\lambda\to0$ with $m$ fixed. Put
\[
 \eps=w_s(y_*),\qquad d_0=\eps^{mp}=\J(y_*).
\]
Since $y_*\in\tfrac12Y$ and $\eps\to0$, the ball
$B(y_*,\eps)$ lies in $Y_0$ for small $\lambda$, and
$\sup_{B(y_*,\eps)}r\leq C_m\eps^m$ by \eqref{radius_small}.

We first pass from the weak estimate of Lemma~\ref{lem_tests}
to a pointwise bound. For every coefficient of $\E$ we have
\begin{equation}\label{smalltests}
                      |j^3 e_\gamma(y_*)|=o(d_0).
\end{equation}
Indeed, take $\eta\in C_c^\infty(B(0,1))$ such that $\int \eta P=P(0)$
for all polynomials of degree at most $mp$. Such a signed test
exists by finite dimensionality. In \eqref{quadratic} take the
derivatives through order three of
$\eps^{-n}\eta((x-y_*)/\eps)$. Taylor expansion of the corresponding
derivatives of $e_\gamma$, uniformly smooth under dilation, bounds
the left hand side of \eqref{smalltests} by
\[
 C_m\big(\eps^{m(1+n/2)-n-5}+\eps^{mp+1}\big)=o(d_0),
\]
since $m/2>n+5$.

At $y_*$ we have $|j^3 X|+|j^3Y'|=O(d_0)$ by \eqref{contact}.
We claim that $|j^2X|+|j^2Y'|=o(d_0)$. Indeed, the jets of
$U_2-U_1,V_2-V_1$ vanish on $\{\psi=0\}\subset\overline W$.
Keeping $z'$ fixed, integrate their derivatives of order at
most two from $\psi=0$ to $\psi(y_*)$. This segment stays in
$\tfrac12Y$ since $y_*\in\tfrac12Y$. By \eqref{contact} the
resulting bound is a constant times
\[
 \int_0^{\psi(y_*)}r_s(v-t_0)^p\dd v
 \leq\frac{r_s(y_*)^p}{p\beta(y_*)}=o(d_0).
\]
Here $\beta$ is decreasing along the normal and
$\beta(y_*)\asymp m/(s_\lambda+\eps)\to\infty$.
This proves the claim. Also $|j^3\Re X|=o(d_0)$ since
$U_2-U_1$ is purely imaginary and $dU_2\to I$ smoothly.

\smallskip\noindent\textit{The cubic terms.}
The two vector fields enter the third order part of \eqref{effective}
with opposite signs. In fact the coefficient of $\p_i^3$, with
no summation, is
\[
                   D_2^{ii}Y'{}^i-D_1^{ii}X^i .
\]
Since $D_j\to I$ smoothly and the three-jets of the fields are
$O(d_0)$, \eqref{smalltests} gives
\begin{equation}\label{fielddiff}
                   |j^3(Y'-X)|=o(d_0).
\end{equation}

\smallskip\noindent\textit{The quadratic terms.}
Write $(\p X)^i{}_j=\p_j X^i$, $\Div X=\p_i X^i$ and use
$\Lt$ for matrix transpose. The second order part of $\E$ is a
symmetric matrix contracting the Hessian. Its entries satisfy
\eqref{smalltests}. Expanding
\eqref{effective} and using
\eqref{fielddiff} yields, through two derivatives at $y_*$,
\begin{equation}\label{second}
              C=(\Div X)I-\p X-(\p X)^\Lt+o(d_0).
\end{equation}
Indeed $B$ contributes $-C$, $\A_1T$ contributes
$-D_1^{ik}\p_kX^j-D_1^{jk}\p_kX^i$ and $S^\Lt\A_2$ contributes
$(\Div Y')D_2^{ij}$ up to terms containing undifferentiated
fields. These terms are negligible through two derivatives.
In the other terms we may replace $D_j$ by $I$ by smooth convergence.
In particular $|j^1 C|=o(d_0)$ and $|j^2 C|=O(d_0)$.

The matrix $D_j/\tr D_j$ is real. Subtracting these two real
matrices and taking imaginary parts gives
\[
 0=\Im\left(\frac{1}{\tr D_2}
             \left(C-\frac{\tr C}{\tr D_1}D_1\right)\right).
\]
Since $|j^2 C|=O(d_0)$ we may replace both $D_j$ in the
coefficients by $I$ at a cost $o(d_0)$ through two derivatives.
By \eqref{second} this says precisely that
$|j^2\mathcal K_I(\Im X)|=o(d_0)$, where
$\mathcal K_I Z=\p Z+(\p Z)^\Lt-\frac2n(\Div Z)I$
is the conformal Killing operator for the Euclidean metric $I$.
Lemma~\ref{lem_cubic} and the bounds for $j^2 X$ and $j^3\Re X$
give $|j^3 X|=o(d_0)$. By \eqref{fielddiff} the same holds for $Y'$.
Together with $|j^1 C|=o(d_0)$ and the definitions of $S,T$,
this contradicts $\J(y_*)=d_0$. Consequently $s_\lambda=0$
for all sufficiently small dilations. This completes the proof
of Theorem~\ref{thm_local} subject to Proposition~\ref{prop_trace}.

\section{An estimate on the product manifold}\label{sec_restrict}
When $h_1=h_2=h$, the hypersurface $\{\ell=1\}$ is characteristic
for the difference of the two Laplacians
$\Delta_{h,x}-\Delta_{h,y}$. We use a tangential multiplier giving
a nonnegative boundary term and a radial multiplier vanishing there.

As in Section~\ref{sec_spheres}, let $d=d_g(x,y)$, $z=r(y)^{1/18}$
and $\ell=d_h(x,y)$. We work on
\[
 \Omega_s=\{(x,y):y\in Y^\circ,\ \ell>1,\ d<4z\},
 \qquad k=n-\tfrac12,\quad W_0=\ell^k .
\]
By \eqref{short} and \eqref{radius_small}, $r/z=o(1)$ and
$\ell r\beta^{3/2}\leq(4+o(1))z\beta^{3/2}=o(1)$. The two integrations by parts use $k>1$
and $k>n-2$, respectively. The gap $n-k=1/2$ will be used in
Section~\ref{sec_annulus}. Here $o(1)$ tends to zero as
$m\to\infty$, uniformly in $s$ and the allowed
dilations. Write $L_1=(\omega_1J_1)^{-1}\A_1$ and
$L_2=(\omega_2J_2)^{-1}\A_2^\Lt$, with leading terms
$-\Delta_{g_1}$ and $-\Delta_{g_2}$, respectively.

\begin{proposition}\label{prop_energy}
Assume that \eqref{metricbound} holds. For $m$ sufficiently
large and $V\in H^2(\Omega_s)$ supported away from $d=4z$
and the lateral faces $y\in\p Y$, we have
\begin{equation}\label{energy}
 \int W_0\beta (|\p_{x,y}V|^2+d^{-2}|V|^2)\dd x\dd y
 \leq C_0\int W_0(|L_{1,x}V|^2+|L_{2,y}V|^2)\dd x\dd y .
\end{equation}
No condition is imposed at $\ell=1$.
\end{proposition}
\begin{proof}
We use the product measure $d\mu=dV_h(x)dV_{h_2}(y)$.
For a smooth real $u$ with the same support restrictions as $V$,
put $p=\nabla_{h,x}u$ and $q=\nabla_{h,y}u$. Both gradients are
taken in $h=h_1$ and identified by $h$-parallel translation along
the joining geodesic. Put $\eta=\ell r\sqrt\beta$ and
\begin{align*}
 N^2&=\int\frac{W_0}{\ell^2}
       \big(|p+q|^2+\eta^2(|p|^2+|q|^2)\big)\dd\mu ,\\
 F^2&=\int W_0\big(|\Delta_{h,x}u|^2+|\Delta_{h_2,y}u|^2\big)\dd\mu .
\end{align*}
We shall prove $N\leq C_0F$. Integrals below are in $d\mu$.
\smallskip\noindent\textit{The tangential derivative.}
The distance in the first metric provides an exact tangential multiplier even for
unequal metrics. Set
\[
 \alpha_0=|d_y\ell|_{h_2}^2,\quad
 \mathsf A=\alpha_0 h_x^{-1}\oplus(-h_{2,y}^{-1}),\quad
 \mathsf P u=\Div_\mu(\mathsf A\,du),\quad X_\ell=\mathsf A\,d\ell,\quad w=\ell^{k-1}.
\]
Then $d\ell(X_\ell)=0$. The connection, divergence $\Div_\mu$, norm of
$d\ell$ and induced surface measure $dS$ below refer to
$h\oplus h_2$. Integration by parts gives
\begin{align}
 -2\int w(X_\ell u)\mathsf P u
 &=2\int_{\ell=1}w|X_\ell u|^2\,\frac{dS}{|d\ell|}
 +\int \frac{W_0}{\ell^2}\mathcal Q(du), \label{rellich}\\
 \mathcal Q(du)&=2(k-1)|X_\ell u|^2+2\ell\Hess\ell(\mathsf A du,\mathsf A du)
 -\ell(\Div_\mu X_\ell) \mathsf A(du,du)\notag\\
 &\hspace{12mm}+O(\ell|\nabla \mathsf A|)|du|^2.\notag
\end{align}
The error term in the last line of \eqref{rellich} is precisely
\[
  2\ell(\nabla_{\mathsf A du}\mathsf A)(d\ell,du)-\ell(\nabla_{X_\ell} \mathsf A)(du,du).
\]
Indeed, in differentiating $X_\ell u$ one uses
\[
 2\Hess u(X_\ell,\mathsf A du)=X_\ell(\mathsf A(du,du))-(\nabla_{X_\ell} \mathsf A)(du,du).
\]
Integration of $wX_\ell(\mathsf A(du,du))$ gives no boundary term since
$d\ell(X_\ell)=0$. The first integration by parts gives the positive
boundary term in \eqref{rellich} since the outward conormal is
$-d\ell/|d\ell|$.

We can replace $h_2$ by $h$ in $\mathcal Q$ with error
$O(r^2)(|p|^2+|q|^2)$. Indeed $\alpha_0-1=D(d_y\ell,d_y\ell)$,
so \eqref{metricerror}, \eqref{short} and $\ell r\beta=o(1)$ give
\[
 |\alpha_0-1|+\ell|d\alpha_0|\leq C_0 r^2 .
\]
The change of connection in $\ell\Hess\ell$ costs at most
$C_0\ell r^3(1+\beta)=o(r^2)$, and the same estimates apply
to $\ell\Div_\mu X_\ell$. This proves the assertion. The integrated
error is $o(1)N^2$ since $r^2/\eta^2\leq1/\beta$.

For equal metrics $X_\ell u$ is the longitudinal component of $p+q$ and the Hessian acts
on $(p,-q)$. The remaining divergence term is small. At either endpoint
$\Delta_h\ell=(n-1)/\ell+O(\ell\delta^2)$ by normal coordinates at the scale of
\eqref{short}, with $\delta=r\beta$. Hence
\[
 \ell|\Delta_{h,x}\ell-\Delta_{h,y}\ell|
 \leq C_0\ell^2\delta^2=o(\eta),\qquad
 \big||p|^2-|q|^2\big|\leq |p+q|(|p|+|q|).
\]
Since $\ell^2\delta^2/\eta=\ell r\beta^{3/2}=o(1)$,
the divergence term is bounded after integration by $o(1)N^2$.
In the equal metric case the Hessian term in \eqref{rellich}
bounds $|p^\perp+q^\perp|^2$ and
$\eta^2(|p^\perp|^2+|q^\perp|^2)$ by \eqref{index}, while $|X_\ell u|^2$
controls the longitudinal component of $p+q$. The missing
component is the relative radial derivative. On the left of \eqref{rellich}, $|X_\ell u|\leq |p+q|+C_0r^2(|p|+|q|)$ and
\[
 \mathsf P u=\alpha_0\Delta_{h,x}u-\Delta_{h_2,y}u+
              \langle d_x\alpha_0,d_xu\rangle_h .
\]
The last term has $L^2(W_0d\mu)$ norm $o(1)N$. Cauchy--Schwarz therefore gives
\begin{equation}\label{tangential}
 \int \frac{W_0}{\ell^2}(|p+q|^2+\eta^2|p^\perp|^2)
 \leq C_0 NF+o(1)N^2 .
\end{equation}

\smallskip\noindent\textit{The radial derivative.}
Hold $y$ fixed. Use the vector field $Y_1=(W_0-1)\nabla_{h,x}(\ell^2/2)$, which
vanishes on the inner boundary. Since $\Hess_x(\ell^2/2)=h+O((\ell\delta)^2)$,
integration by parts with respect to $dV_h(x)$ gives
\begin{align*}
 -2\int (Y_1u)\Delta_{h,x}u
  &=\int \big(((k-n+2)W_0+n-2)|p|^2-2kW_0|p^\perp|^2\big)\\
  &\quad+\int O(W_0(\ell\delta)^2)|p|^2 .
\end{align*}
Indeed, for fixed $y$ the integrand is
$(\mathcal L_{Y_1}h-(\Div_{h,x}Y_1)h)(p,p)$. Multiply the
identity by $r^2\beta$ before integrating in $y$. The left hand
side is bounded in absolute value by $2(\sup\eta)NF$, since
$|Y_1|_h\leq W_0\ell$. As $k>n-2$ and $\ell\delta=o(1)$,
\[
 \int W_0 r^2\beta|p|^2
 \leq C_0\left((\sup\eta)NF+\int\frac{W_0}{\ell^2}
                 \eta^2|p^\perp|^2\right).
\]
Using $|q|^2\leq2|p+q|^2+2|p|^2$ and $\sup\eta=o(1)$,
we obtain from \eqref{tangential} that
$N^2\leq C_0 NF+o(1)N^2$, whence $N\leq C_0 F$.

Finally
\[
 \Div_{h,x}(W_0\nabla_{h,x}\log\ell)
       =(k+n-2+O((\ell\delta)^2))W_0/\ell^2 .
\]
The inner flux is negative. Multiplying by $r^2\beta |u|^2$
and integrating, we obtain
\[
 \int W_0 r^2\beta\ell^{-2}|u|^2
 \leq C_0\int W_0 r^2\beta\ell^{-1}|u||p|.
\]
By Cauchy--Schwarz and the preceding estimate this gives
\begin{equation}\label{hardy}
 \int W_0 r^2\beta (|p|^2+|q|^2+\ell^{-2}|u|^2)\leq C_0 F^2 .
\end{equation}
Apply the estimate to real and imaginary parts.

\smallskip\noindent\textit{Returning to the equations.}
Put $R_1=e^\phi r$, so $h_j=R_1^{-2}g_j$, and let
$a=(n-2)/2$, $b=\log R_1$. For each $j$ write
$L_j=-\Delta_{g_j}+Z+Q$, suppressing the index on the
lower order coefficients. The product rule gives
\[
 \begin{aligned}
 R_1^{a+2}L_j R_1^{-a}&=-\Delta_{h_j}+\widetilde Z+\widetilde Q,\\
 \widetilde Z&=R_1^2 Z,\\
 \widetilde Q&=R_1^2(Q+a\Delta_{g_j} b-a^2|db|_{g_j}^2-aZ(b)).
 \end{aligned}
\]
Thus $|\widetilde Z|_{h_j}\leq C_0 r$ and
$|\widetilde Q|\leq C_0\delta^2$ by \eqref{radius_bounds}.
When $n=2$ no conjugation is needed. By \eqref{hardy} the sum
of the squared weighted norms of the lower order terms is at most
\[
 C_0\sup(\beta^{-1}+\ell^2r^2\beta^3)F^2=o(1)F^2 .
\]
Consequently the two conjugated operators may replace the
Laplacians on the right of \eqref{hardy}. Take
$u=(R_1(x)R_1(y))^a V$. Since $R_1(x)\asymp R_1(y)\asymp r$
and $d\mu\asymp r^{-2n}\dd x\dd y$, the powers of $r$ cancel
on the right by $2(a+2)+2a=2n$. On the left the derivatives of
the conjugating factor introduce terms bounded by
$C_0 W_0\beta^3|V|^2$ in coordinate measure. These are absorbed
by the term with $d^{-2}$ since $d\beta=o(1)$. We obtain
\eqref{energy}, first for smooth $V$ and then by approximation
in $H^2$ for fixed $s>0$.
\end{proof}

\section{The annulus estimate. Proof of Proposition~\ref{prop_trace}}\label{sec_annulus}
Recall that $z=r^{1/18}$ and $k=n-1/2$. We cut off the kernel at
distance $z$ and use \eqref{commutation} to estimate the resulting
error in terms of the kernel at distance comparable to $r$.
We have $L_{1,x}H=0$ and $L_{2,y}H=F_0$, where
$F_0=(\omega_2 J_2)^{-1}B_y^\Lt G$. By \eqref{Greenbounds}
and Section~\ref{sec_spheres},
\[
 |F_0|\leq C
 \begin{cases}
 d^{-n}\J(y) &\text{in (i), (ii)},\\
 d^{2\alpha-n}|f(y)| &\text{in (iii)} .
 \end{cases}
\]

\subsection{Cutting off the kernel}
Let $\xi$ be smooth, one below 1 and zero above 2. In
Proposition~\ref{prop_energy} take $V=\chi(y)\xi(d/z)H$. On
$\Omega_s$ we have $d>2r/3$ by \eqref{short}, so $H$ is defined
there by \eqref{spheres}. On $2r<d<3r$ we have $\ell>1$ and $\xi=1$.
Thus the left side
controls $\|\chi M\|_2^2$, where $\|\cdot\|_2$ is the norm in
$L^2(Y,\dd y)$. On $\supp d\chi$ either the center is exterior, or
$t>t_0/2$, $r\geq(t_0/2)^m$ and $d>2r/3>d_*$. In the latter case
the weights and cutoff derivatives are bounded by $C_m$. Thus
derivatives of $\chi$ cost at most $C_m$ by Lemma~\ref{lem_preparation},
uniformly in the small dilation in (i).

The source on $d<4z$ contributes at most $C_m A_s^2$.
Indeed, $W_0\asymp(d/r)^k$ and integration in the radial variable
$\tau$ gives in (i), (ii)
\[
 r^{-k}\int_{2r/3}^{4z}\tau^{k-n-1}\dd\tau\leq C r^{-n}.
\]
In (iii) we obtain
$r^{-k}\int_0^{4z}\tau^{k+4\alpha-n-1}\dd\tau
\leq C r^{-k}$ since $k+4\alpha>n$ even when $n=2$.

Since $|\p^j\log z|\leq C_j\beta^j$ and $z\beta=o(1)$, we have
$|\p^j\xi(d/z)|\leq C z^{-j}$ on $z<d<2z$ for $j=1,2$.
On $D_z=\{z/2<d<3z\}$ put $w_0=(z/r)^k z^{-2}$. Then
$|\p\log w_0|\leq C/z$. Test $(L_{1,x}+L_{2,y})H=F_0$ against $\chi^2
w_0\xi_1(d/z)^2\overline H$ in the original metric volumes, where $\xi_1$ is
supported in $(1/2,3)$ and one on $[1,2]$. Integration by parts and taking real
parts bound the gradient error on the transition by
\[
 C_m+C\int_{D_z}\chi^2 w_0(z^{-2}|H|^2+z^2|F_0|^2)\dd x\dd y .
\]
Here first derivatives of $H$ on the right of the integration by parts are absorbed
by half the positive gradient form. Thus
\begin{equation}\label{outer}
 \|\chi M\|_2^2\leq C_m A_s^2+
 C\int_{D_z}\chi^2 (z/r)^k z^{-4}|H|^2\dd x\dd y .
\end{equation}

\subsection{The intermediate annulus}
In (i), (ii) put $v=1$, $a=0$. In (iii) use $v,a$ from \eqref{electric_mom}. Thus
$\RR_1^\Lt v=av$ in every case. For $d(x,y)\asymp z$ put
\[
    R_x(w,y)=G(x,w)-G(x,y)\frac{v(w)}{v(y)} .
\]
Since $K=G\RR_1$ by Lemma~\ref{inner} and $K=H$ here, we have
\begin{equation}\label{one_value}
 H(x,y)=a(y)G(x,y)+\langle\RR_1(\cdot,y),R_x(\cdot,y)\rangle .
\end{equation}
The pairing is integration in $w$ with respect to $\dd w$ without
conjugation. Only the cancellation $R_x(y,y)=0$ is needed, even
in (i) and (ii).
Indeed, for $d(w,y)<3r$ we have $d(x,w)\asymp z$. By
\eqref{Greenbounds} and $2\alpha\geq1$,
\[
 |G(x,w)|+z|\p_wG(x,w)|\leq Cz^{2\alpha-n}\leq Cz^{1-n}.
\]
Since $v$ is $C^1$ and bounded away from zero, subtraction at $w=y$ gives
\[
 |R_x(w,y)|+r|\p_wR_x(w,y)|\leq Crz^{-n}.
\]
In \eqref{one_value} move the commutator in \eqref{commutators}
onto $R_x(\cdot,y)$ and use
$\int_{2r<d<3r}|H|\dd x\leq C r^{1+n/2}M(y)$. We obtain
\[
   |H(x,y)|\leq C z^{-n}\big(|a(y)|+r^{n/2}M(y)\big).
\]
The volume of the annulus in the first variable is $O(z^n)$.
Thus the last term in \eqref{outer} is bounded by
\[
 C\int_Y\chi^2 r^{n-k}z^{k-n-4}
                 \big(r^{-n}|a|^2+M^2\big)\dd y .
\]
This explains our choice of the intermediate radius. Indeed,
\[
              r^{n-k}z^{k-n-4}=r^{1/2}z^{-9/2}=r^{1/4}.
\]
The term with $a$ is bounded by $C_m A_s^2$ by \eqref{A_def}.
In (i) the coefficient of $r^{1/4}M^2$ is uniform in $m$ and
the small dilation. Indeed, it uses only $C_0$ in \eqref{energy},
the uniform coefficient and cutoff bounds, $W_0\asymp(d/r)^k$
and \eqref{Greenbounds}. The latter is uniform under
\eqref{dilation} since $\lambda^{n-2}(\lambda z)^{2-n}=z^{2-n}$.
The bounds from Lemma~\ref{lem_preparation} on $\supp d\chi$
enter only the additive term $C_m A_s^2$. Thus we may choose
$m$ so large that $C_0\sup_Y r^{1/4}<1/2$ by \eqref{radius_small}
and absorb the term with $M^2$ on the left of \eqref{outer}.

In (ii) and (iii) the dilation is fixed.
On $r<r_{\rm c}$, with $r_{\rm c}>0$ sufficiently small,
the term with $M^2$ is absorbed in the left hand side of
\eqref{outer}. For $r\geq r_{\rm c}$ the annuli over $\supp\chi$
lie in the compact subset
\[
 y\in\supp\chi,\qquad 2\max\{r_{\rm c},t_+^m\}\leq d\leq3\sup_Y r_1
\]
of \eqref{uniontube}. Their contribution is bounded independently
of $s$ by local square integrability there. This proves
Proposition~\ref{prop_trace} and completes the proof of
Theorem~\ref{thm_local}.

\section{The nonlinear problem. Proof of Theorem~\ref{thm_main}}\label{sec_global}
\subsection{The boundary relation}
Write $P=P_{g,A,q}$ and $P_j=P_{g_j,A_j,q_j}$. The Dirichlet
realization $P_D:H^2(M)\cap H^1_0(M)\to L^2(M)$ has index zero,
being a compact perturbation of the Dirichlet Laplacian. If $v\in L^2$
annihilates its range, put $T=P+\Delta_g$ and $R_0=(-\Delta_g)_D^{-1}$.
Testing on $R_0F$ gives $v=-R_0T^\top v$, first in $H^1_0$ since
$T^\top v\in H^{-1}$, then in $H^2$. Thus the annihilator is the
Dirichlet kernel of $P^\top$, the converse following from Green's formula
\[
 \int_M\big((Pu)v-u P^\top v\big)\dd V_g
   =\int_{\p M}\big(u\,\mathcal N_{g,-A}v-v\,\mathcal N_{g,A}u\big).
\]
Subtracting an extension of the trace and applying the Fredholm
alternative, we see that $f\in C_c^\infty(\Gamma)$ is admissible
precisely when it annihilates the normal densities of this kernel
on $\Gamma$. This gives finitely many conditions against smooth densities.

Let $u$ solve $P_1u=0$ and $v$ solve $P_2^\top v=0$ with
traces in $C_c^\infty(\Gamma)$. By the inclusion of the Cauchy
data sets we may replace $u$ by a solution on $M_2$ with the
same data. Green's formula gives
\begin{equation}\label{pair_boundary}
 \int_\Gamma\big(v\,\mathcal N_{g_1,A_1}u-
                       u\,\mathcal N_{g_2,-A_2}v\big)=0.
\end{equation}

\subsection{Boundary determination}\label{sec_boundary}
We show that after gauge transformations the full boundary
jets of $g,A,q$ agree on $\Gamma$ in boundary normal coordinates.
For the boundary determination of the metric and a unitary
connection by factorization see \cite{LU,Cekic}. For the conformal
gauge at the boundary see also \cite{DKSU,LLSconf}. We give a
direct argument, in order to treat complex $A$ and to allow
zero to be a Dirichlet eigenvalue.

In boundary normal coordinates $(x',t)$, with $t$ the inward
distance, write $A=A_\parallel+A_t\dd t$, where $A_\parallel$
is tangential. By a positive conformal gauge with $c|_{t=0}=1$
and $\p_t c|_{t=0}=0$, arrange that $\Re q$ is flat on the boundary,
that is, all its normal derivatives, including the value, vanish.
In fact, solving
$(-\Delta_g+\Re q)c=O(t^\infty)$ determines the normal Taylor coefficients
successively. Borel extension in a collar and a cutoff to one give a positive smooth
function. In the new boundary normal coordinates set $A_t=0$ by solving
$\p_t\kappa=-iA_t\kappa$ with $\kappa=1$ at $t=0$. The exponential of the cutoff
integral extends the gauge. Both changes preserve the data.

Identify the two collars by their boundary normal coordinates
$(x',t)$ and write $g_j=dt^2+h_j$, $J_j=\sqrt{\det h_j}$.
For functions $w,z$ supported in this chart put
\[
 \mathcal B_j(w,z)=
 \int J_j\big[g_j^{-1}(dw+iA_jw,dz-iA_jz)+q_jwz\big]\dd x'\dd t .
\]
We use \eqref{pair_boundary} with two solutions concentrated near
the boundary. The advantage of taking the difference of the two
forms is that only the leading amplitudes will be needed at
every step of the induction.

\smallskip\noindent\textit{Construction of the solutions.}
Fix a real tangential covector $\xi\ne0$ and take
$\chi_1,\chi_2$ smooth with compact support in the boundary chart
in $\Gamma$. Write $\rho_j=|\xi|_{h_j(x',0)}$. For any positive
integer $N$ and frequency $\lambda\to\infty$, put $\tilde t=\lambda t$ and let
$\zeta$ be a collar cutoff equal to one near zero. We can choose
\[
 \begin{aligned}
 w&=e^{i\lambda x'\cdot\xi}\zeta(t)
       \sum_{r=0}^N\lambda^{-r}w_r(x',\tilde t),&
 w_0&=\chi_1 e^{-\rho_1\tilde t},\\
 z&=e^{-i\lambda x'\cdot\xi}\zeta(t)
       \sum_{r=0}^N\lambda^{-r}z_r(x',\tilde t),&
 z_0&=\chi_2 e^{-\rho_2\tilde t},
 \end{aligned}
\]
such that $\|P_1 w\|_2+\|P_2^\top z\|_2=O(\lambda^{1/2-N})$.
Indeed, conjugate $P_1$ by the first exponential, divide by
$\lambda^2$ and expand at $t=\tilde t/\lambda$ in powers of
$\lambda^{-1}$. The leading operator is
$-\p_{\tilde t}^2+\rho_1^2$. Each successive equation has the form
\[
 (-\p_{\tilde t}^2+\rho_1^2)w_r=e^{-\rho_1\tilde t}p_r(x',\tilde t),
 \qquad w_r|_{\tilde t=0}=0,\quad r\geq1,
\]
where $p_r$ is polynomial in $\tilde t$ with smooth coefficients
supported in $\supp\chi_1$. Solve by taking $w_r=e^{-\rho_1\tilde t}\widetilde p_r$,
where $-\widetilde p_r''+2\rho_1\widetilde p_r'=p_r$ and $\widetilde p_r(0)=0$. The same construction
applies to $z$. Taylor's formula bounds the residual by
$C_N\lambda^{1-N}(1+\tilde t)^{C_N}e^{-c\tilde t}$, giving the stated estimate.

By integration by parts the compatibility conditions on the traces
are $O(\lambda^{-N})$ for every $N$. For each operator subtract
the corresponding combination of fixed functions in $C_c^\infty(\Gamma)$
dual to a basis of the conditions. All traces are thus supported
in a fixed compact subset of $\Gamma$. Lift the corrections and
apply bounded Dirichlet right inverses to the residuals, now in
the respective ranges. This gives solutions as in \eqref{pair_boundary} with
\[
                \|u-w\|_{H^2}+\|v-z\|_{H^2}=O(\lambda^{1/2-N}).
\]

\smallskip\noindent\textit{Recovery of the jets.}
The coefficient of $\lambda$ in \eqref{pair_boundary} gives
\[
       \int \chi_1\chi_2\big(J_1\rho_1-J_2\rho_2\big)|_{t=0}\dd x'=0 .
\]
Squaring the resulting pointwise identity recovers
$(\det h)h^{-1}$ and therefore $h=h_1|_{t=0}=h_2|_{t=0}$, since
$n-1>1$. Put $\rho=|\xi|_h$ and $v_\xi=h^{-1}\xi/\rho$.
For any fixed $m\geq1$, taking $N\geq m+3$ and integrating
by parts in the common collar gives
\begin{equation}\label{collaridentity}
             \mathcal B_1(w,z)-\mathcal B_2(w,z)=o(\lambda^{1-m}).
\end{equation}
Indeed, the interior terms are $O(\lambda^{-N})$ since the
$L^2$ norms of $w,z$ are $O(\lambda^{-1/2})$. The boundary terms
cancel by \eqref{pair_boundary} up to $O(\lambda^{3/2-N})$ by
the trace estimate, since the uncorrected normal derivatives
are $O(\lambda)$ in $L^2$ on the fixed supports.

For any pair of corresponding coefficients write $\delta F=F_1-F_2$
and let $|_0$ denote restriction to $t=0$.
Assume that the preceding jets agree, and set
\[
 H_m=\delta\p_t^m h|_0,\qquad
 D_A=\delta\p_t^{m-1} A_\parallel|_0,\qquad
 Q_m=\delta\p_t^{m-2}q|_0,
\]
where all terms involving $Q_m$ are omitted for $m=1$. In the
following formula $g$ and $J$ at $t=0$ are the common boundary
values. The first term in the difference of the principal matrices is
\[
 \delta(Jg^{-1})=
 \frac{t^m}{m!}J(x',0)
 \left(\tfrac12(\tr_h H_m)g^{-1}-H_m^\sharp\right)\Big|_{t=0}
 +O(t^{m+1}),
\]
where $H_m^\sharp$ has both tangential indices raised and has zero
normal components. In \eqref{collaridentity} the leading covectors
of $dw,dz$ are $\lambda(i\xi,-\rho)$ and
$\lambda(-i\xi,-\rho)$ times the corresponding leading solutions.
Hence, after removing the common factor
$J(x',0)\chi_1\chi_2 e^{-2\lambda\rho t}$, the terms contributing at
order $\lambda^{1-m}$ after integration are
\[
 \lambda^2\rho^2(\tr_h H_m-H_m(v_\xi,v_\xi))\frac{t^m}{m!}
 +2\lambda\rho D_A(v_\xi)\frac{t^{m-1}}{(m-1)!}
 +Q_m\frac{t^{m-2}}{(m-2)!}.
\]
The other terms integrate to $O(\lambda^{-m})$ by the exponential
decay in $\tilde t$. In particular the difference of the terms quadratic
in $A$ is $O(t^{m-1})$. Using
$\int_0^\infty e^{-2\lambda\rho t}t^r\dd t/r!=(2\lambda\rho)^{-r-1}$
and varying $\chi_1,\chi_2$ gives
\[
  \tfrac14(\tr_h H_m-H_m(v_\xi,v_\xi))+D_A(v_\xi)+Q_m=0.
\]
The odd part gives $D_A=0$. Since $\Re q_j$ are flat, the real
even part gives $H_m=(\tr_h H_m)h$, hence $H_m=0$ by taking the trace.
For $m\geq2$ the remaining equation gives $Q_m=0$. This completes
the induction.

\subsection{Extension across the measurement set}\label{sec_cap}
As in \cite[Proposition~2.2]{OAI}, in a common patch move the boundary to $t=-\epsilon b_0(x')$ with $0\leq b_0\in
C_c^\infty(\Gamma)$ positive exactly on a coordinate ball $\Gamma_*\Subset\Gamma$.
Use a common smooth extension to the cap $E=\{-\epsilon b_0<t<0\}$. Write $N_j$ for
the enlarged manifolds.

We may achieve invertibility of both enlarged Dirichlet operators by adding a common
potential supported in $E$. For one operator let $e_i,h_i$ be bases of its
forward and transpose Dirichlet kernels. Choose points $p_l\in E$
so that both $D=(e_i(p_l))_{i,l}$ and $D'=(h_j(p_l))_{j,l}$ are
invertible. Indeed the tuples suitable for each matrix form an
open dense set. In any product of open balls choose the columns
successively outside the span of the preceding ones by unique
continuation. As real functions $\omega\in C_c^\infty(E)$ approximate
$\sum_l\delta_{p_l}$ in the sense of measures, the matrix
$(\int \omega e_i h_j\dd V_g)_{i,j}$ tends to $D(D')^\Lt$.
It is therefore invertible for a suitable $\omega$. Interpolating
between the choices for the two operators, we avoid the finitely
many roots of the two determinant polynomials. Empty kernels impose
no condition.

Adding $\eta\omega$ works for all sufficiently small real nonzero $\eta$. Otherwise
a sequence of normalized null solutions converges along a subsequence in $L^2$ to a
nonzero null solution at $\eta=0$, by the Dirichlet estimate. Testing against $h_j$
and dividing by $\eta$ contradicts invertibility of the matrix. The argument also
applies with bounded complex electric potentials and smooth drifts, which will be
used in Section~\ref{sec_electric}.

Let $R_j$ be the enlarged inverses, with kernels $G_j$ relative to metric volume.
Given $f\in C_c^\infty(E)$, match the trace and normal density of $R_1f$ on the
original manifold by a solution on $M_2$. Its trace is supported in $\supp b_0$.
Glue it to $R_1f$ on $E$. To see the result is in $H^1_0(N_2)$, subtract $R_1 f$
times a collar cutoff equal to one on the cap, extending in the common coordinates.
The remaining difference has zero trace on the old boundary and extends by zero.
Interior tests meet the seam only in $\Gamma_*$, where the covariant conormal
derivatives agree. Uniqueness gives $R_1 f=R_2 f$ in $E$, hence
\begin{equation}\label{cap}
       G_1=G_2\quad\text{on } E^2\setminus\diag .
\end{equation}

\subsection{Point evaluations}

Fix a nonempty open $E_0\Subset E$. For $f\in C_c^\infty(E_0;\C)$
write $u_j^f=R_j f$. Choose $s_j$ smooth, positive in $N_j^\circ$
and equal to inward distance near $\p N_j$. Then
$I_j(x)f=(u_j^f/s_j)(x)$ extends smoothly to the boundary with
value the inward normal derivative.

By Lemma~\ref{lem_evaluation} in Appendix~\ref{app_jets},
$I_j$ is nowhere zero and its values at distinct points are not
proportional. We can prescribe first jets at interior points
and tangential first jets of these divided solutions on the
boundary. The same holds for $v_j^h=R_j^\top h$ with
$h\in C_c^\infty(E_0;\C)$. The identity \eqref{cap} also gives
equality of the transpose kernels on the cap.

\subsection{The maximal identification}
We follow the continuation of the identification from the
common exterior in \cite[Section~7]{OAI}. The two scalar factors
in \eqref{densitygauge} will be recovered separately.
Consider connected open sets $W\subset N_1^\circ$ containing $E$ with a smooth
embedding $\Phi:W\to N_2^\circ$ and smooth nowhere zero functions $a,b$, $ab>0$,
satisfying the pulled back density identity \eqref{densitygauge}, normalized by
$\Phi=\Id$, $a=b=1$ on $E$. On such a set
\begin{equation}\label{match}
 u_1^f=a\,u_2^f\circ\Phi,\qquad v_1^h=b\,v_2^h\circ\Phi .
\end{equation}
Indeed the sources lie in $E$ and $\Phi^{-1}(E)=E$. The equations and their
transposes agree under the indicated changes, so use unique continuation from $E$.
By Lemma~\ref{lem_evaluation} these identities determine $\Phi,a,b$ pointwise, and
the first identity forces injectivity even on a union. Thus there is a largest such
$W$. The Green functions satisfy
\[
 G_1(x,y)=a(x)b(y)G_2(\Phi x,\Phi y)\quad\text{on }W^2\setminus\diag .
\]
This follows first for $y\in E_0$ by the forward identity, then by unique
continuation in the transpose variable on the connected set
$W\setminus\{x\}$.

At a limiting pair $(p,q)$ of the graph, the two factors $a(s_2\circ\Phi)/s_1$ and
$b(s_2\circ\Phi)/s_1$ have finite nonzero limits. For the first, test on a source
for which $I_2(q)f\ne0$, and use nonvanishing of $I_1(p)$ to exclude zero. The
second follows in the same way. Proportionality of the evaluations implies that both
projections of the closed graph are injective. Since the closed graph
is compact, each projection is a homeomorphism onto its image.
In particular, given any neighborhood of $q$, all points of $W$
sufficiently close to $p$ are mapped into this neighborhood.

Choose reference sources $f_0,h_0$ so that, writing
$u_j^0=u_j^{f_0}$ and $v_j^0=v_j^{h_0}$, the divided solutions
$u_j^0/s_j$ and $v_j^0/s_j$ are nonzero at the limiting pair.
For any forward source let $r_j^f=\Re(u_j^f/u_j^0)$, using the
divided solutions at the boundary.
Along the graph, with $c=(ab)^{1/2}$,
\begin{equation}\label{ratio_norm}
 r_1^f=r_2^f\circ\Phi,\qquad
 |dr_1^f|_{g_1}=c^{2/(n-2)}|dr_2^f|_{g_2}\circ\Phi .
\end{equation}
Choose $f$ so both differentials are nonzero at the limiting pair, avoiding two
proper real subspaces. For this choice of $f$ the functions
\begin{equation}\label{normalratio}
 S_j=|u_j^0 v_j^0|^{1/2}|dr_j^f|_{g_j}^{-(n-2)/2}
\end{equation}
agree on the closed graph near that pair. Indeed the numerator
in \eqref{normalratio} acquires the factor $|ab|^{1/2}=c$,
whereas the power of $|dr_j^f|$ acquires $c^{-1}$. They are smooth, positive inside and
vanish simply on the boundary since
$|u_j^0v_j^0|^{1/2}=s_j|(u_j^0/s_j)(v_j^0/s_j)|^{1/2}$. Thus interior points can
correspond only to interior points.

\subsection{Continuation at a point of contact}
If $W\ne N_1^\circ$, take an interior ball in $W$ touching its relative boundary at
$p$. By compactness and the graph property there is a unique limit $q\in N_2^\circ$.
Neither point lies in $E$. The two factors in \eqref{match} have nonzero limits and
$c$ has a positive limit. Choose new sources $f_i,h_i$,
$i=0,\ldots,n$, and write $u_j^i=u_j^{f_i}$, $v_j^i=v_j^{h_i}$.
At $p$ prescribe the first jets (value and differential) of
$u_1^0,v_1^0$ to be $(1,0)$ and those of $u_1^i,v_1^i$ to be
$(0,e^i)$ for $1\leq i\leq n$, with $(e^i)$ a real orthonormal coframe. Use
the same sources on the second manifold. The functions
\[
 x^i=\Re(u_j^i/u_j^0)
\]
vanish at the two points and give coordinates at both by
\eqref{ratio_norm} applied to all real linear combinations.
By the closed graph property and \eqref{ratio_norm} we may take
a common coordinate ball $U$ about zero, away from $\overline{E_0}$
on both manifolds, with $\Phi$ the identity on $W\cap U$. The part
$W_p$ of $U$ inside the touching ball is the exterior side in
Theorem~\ref{thm_local}.

Put $k_j=u_j^0$, $l_j=v_j^0$ and normalize by setting
\[
 \widehat{\A}_j=l_j\A_j(k_j\,\cdot),\qquad
 \widehat G_j(x,y)=\frac{G_j(x,y)}{k_j(x)l_j(y)},\qquad
 U_j^i=\frac{u_j^i}{k_j},\quad V_j^i=\frac{v_j^i}{l_j}.
\]
Since $\widehat{\A}_j1=\widehat{\A}_j^\Lt1=0$, the zeroth order
term vanishes and the drift is divergence-free. Thus we have \eqref{balanced} with
\[
       \omega_j=\frac{k_jl_j}{|k_jl_j|},\qquad
       \widehat g_j=|k_jl_j|^{2/(n-2)}g_j
\]
since $k_jl_jD(g_j)=\omega_jD(\widehat g_j)$.
The normalized operators and both families of solutions agree on
$W_p$ by \eqref{densitygauge} and \eqref{match}. Their first jets
at zero agree by smoothness. Thus \eqref{frames} holds. Both
phases equal one there since $k_1(p)l_1(p)=1$ and
$k_2(q)l_2(q)=1/\lim(ab)>0$.
The normalized kernels agree on $W_p^2\setminus\diag$ and satisfy
$\widehat{\A}_{j,x}\widehat G_j
=\widehat{\A}_{j,y}^{\Lt}\widehat G_j=\Del$.
For example, in the first equation the two remaining factors
on the diagonal are $l_j(x)/l_j(y)$.

Take $G=\widehat G_1$ and define $H$ on the cross off the diagonal by
\[
 H=\widehat G_1-\widehat G_2\quad\text{for }x\in W_p,\qquad
 H=0\quad\text{for }y\in W_p .
\]
Since $B=\widehat{\A}_2-\widehat{\A}_1$ vanishes on $W_p$,
\eqref{H_eq} holds on both parts of the cross. The bound on $H$
follows from \eqref{Greenbounds}. Theorem~\ref{thm_local}(i)
gives equality of the normalized operators after shrinking $U$.
Hence $a=k_1/k_2$ and $b=l_1/l_2$ extend the density identity,
with $ab>0$ by comparison of principal terms. By \eqref{match}
they agree with the original factors on all of $W\cap U$.
The normalized forward and transpose solutions for every source
agree on $U$ by continuation from $W_p$. Thus \eqref{match} holds
on the enlarged set and guarantees injectivity, contradicting maximality.

It follows that $W=N_1^\circ$. Its image is open and relatively closed in
$N_2^\circ$ by compactness and the boundary type of graph limits. Thus the interiors
are diffeomorphic, and the closed graph gives a homeomorphism of the compact
manifolds. At each boundary pair use $n-1$ ratios on the target with independent
tangential differentials, together with \eqref{normalratio}. These are smooth
coordinates up to the boundary and have smooth pullbacks. Reverse the roles to
obtain smoothness of the inverse. Multiplying the divided evaluation ratios by
$s_1/(s_2\circ\Phi)$ now extends $a,b$ smoothly and without zeros.

\begin{remark}\label{rem_real}
If $A_1=A_2=0$, take $l_j=k_j$ and $V_j=U_j$ by symmetry.
Then $Y'=(dU_1)^{-1}dU_2 X$, so \eqref{fielddiff} follows directly
from smooth convergence of the Jacobians to $I$. The cubic tests
can be omitted.

If in addition the potentials are real, use real solutions.
Now $U_j=V_j=x$, $\omega_j=1$ and $S=T=0$. The coordinates are
harmonic for $|k_j|^{4/(n-2)}g_j$. In this case
$\E=B=-C^{ik}\p_{ik}$, and $\E(x^ix^k)=-2C^{ik}$.
Already the first derivatives and values in \eqref{smalltests}
contradict \eqref{contact}. No conformal Killing calculation is needed.
\end{remark}

\subsection{Removal of the cap}
Since the extended map fixes the cap, it maps
$M_1^\circ=N_1^\circ\setminus\overline E$ onto $M_2^\circ$.
Taking closures identifies the original manifolds. If
the initial collar gauges were $(c_j,\kappa_j)$, replace the recovered factors by
\[
     \frac{c_1c}{c_2\circ\Phi},\qquad
     \frac{\kappa_1\kappa}{\kappa_2\circ\Phi},
\]
respectively. Continue to write $c,\kappa$ for these new factors and $a=c\kappa$.
Then \eqref{gauge_eq} holds in the interior and the boundary conditions hold on
$\Gamma_*$. For any matched original Cauchy pair the two solutions $u_1$ and
$a\,u_2\circ\Phi$ solve the same equation with identical Cauchy data on $\Gamma_*$.
By boundary unique continuation they agree throughout. Thus for
every admissible trace $f$ on $\Gamma_1$,
\[
 f(x)=a(x)f_2(\Phi x),\qquad x\in\Gamma_1,
\]
where $f_2=f\circ\iota^{-1}$ on $\Gamma_2$ and $f_2=0$ elsewhere
on $\p M_2$. Point evaluations at distinct points of $\Gamma_1$
are independent on the admissible traces, since the annihilator
of these traces consists of smooth densities. Taking $f(x)\ne0$
gives $\Phi x\in\Gamma_2$. Independence then gives
$\Phi x=\iota(x)$ and $a(x)=1$.
Since the induced metrics agree by Section~\ref{sec_boundary},
we have $c=1$ and hence $\kappa=1$ on $\Gamma$. Comparing the
covariant normal derivatives leaves $f\p_{\nu_{g_1}}c=0$ on
$\Gamma$. This proves the last condition, even for disconnected $\Gamma$, and
completes the proof of Theorem~\ref{thm_main}.

\subsection{Proof of Corollary~\ref{cor_pure}}\label{proof_cor_pure}
In part~(i), since $q_1=q_2=q_*$ is constant, \eqref{gauge_eq} gives
\[
  -\Delta_{g_1}c=q_*\big(c^{(n+2)/(n-2)}-c\big).
\]
As $c>0$, the right hand side is a smooth multiple of $c-1$.
Since $c-1$ has zero Cauchy data on $\Gamma$, boundary unique
continuation gives $c=1$. Thus $\Phi^*g_2=g_1$.

In part~(ii) let $(M,g)$ be the common manifold and write
$\Phi^*g=e^{2\omega}g$, where $\omega=2\log c/(n-2)$.
On $\Gamma$ we have $\Phi=\Id$ and $\omega=d\omega=0$.
Hence $d\Phi=I$ there, since it is an isometry fixing tangent
vectors and preserving the inward unit normal. We recall why
these data determine $\Phi$ on $M$. Let
$\mathsf P=(\operatorname{Ric}_g-\operatorname{Scal}_g
\,g/(2(n-1)))/(n-2)$ be the Schouten tensor. The conformal
transformation laws for the connection and the Schouten tensor give
\[
 \begin{aligned}
 (\nabla d\Phi)(X,Y)&=d\Phi\big((X\omega)Y+(Y\omega)X
                           -g(X,Y)\nabla\omega\big),\\
 \Hess_g\omega&=\mathsf P-\Phi^*\mathsf P+
       d\omega\otimes d\omega-\tfrac12|d\omega|_g^2g .
 \end{aligned}
\]
In particular, the first equation gives $\nabla d\Phi=0$ on
$\Gamma$, so $\Phi$ and $\Id$ have the same two-jet there.
Along any smooth curve starting on $\Gamma$ these equations
form a first order system for $\Phi,d\Phi,\omega,d\omega$.
The pair $(\Id,0)$ satisfies the same equations with the same
initial data. Thus $\Phi=\Id$ and $c=1$ on $M$ by uniqueness
and connectedness, cf.\ \cite[Theorem~3.3]{LL}. We conclude
by \eqref{gauge_eq}.

\section{The linearized metric problem. Proof of Theorem~\ref{thm_tensor}}\label{sec_tensor}

Write $P=-\Delta_g$ and $Xu=du(X)$. For smooth $u$ let
$B_ku=-\Div_g(b(k)\,du)$ in the sense of distributions, where
$b(k)\,du$ is the vector field with components $b(k)^{ij}\p_j u$.
We use metric volume and take real functions by bilinearity.
For $X\in H^1$ and smooth $u,v$, one of which is compactly
supported in the interior, we have
\begin{equation}\label{gauge_lin}
 \int b(\mathcal L_X g)(du,dv)\dd V_g
       =-\int\big((Xu)Pv+(Xv)Pu\big)\dd V_g .
\end{equation}
Indeed, expanding the Lie derivative gives
\[
 b(\mathcal L_Xg)(du,dv)=\Div_g\big(\langle du,dv\rangle_g X\big)
   -\langle d(Xu),dv\rangle_g-\langle du,d(Xv)\rangle_g .
\]
For $u,v$ as in Theorem~\ref{thm_tensor} and $X$ tangent to
$\p M$ with $X|_\Gamma=0$, the divergence integrates to zero and
$Xu,Xv$ have zero trace. This proves sufficiency.

\subsection{A bilinear form on sources}
Suppose \eqref{density_eq} holds. Attach the cap $E$ of
Section~\ref{sec_cap}, extend $g$ smoothly and $k$ by zero,
and denote the enlarged manifold by $N$. Let $G=P_D^{-1}$ be
the Dirichlet inverse on $N$. Set
$B=B_k$ and, for smooth sources $\alpha$, let
\[
             u_\alpha=G\alpha,\qquad w_\alpha=GBu_\alpha\in H^1_0(N).
\]
Here $G$ acts on $H^{-1}(N)$ by the weak Dirichlet solution operator.

Let $U\subset N^\circ$ be open and $X\in H^1_{\rm loc}(U;TN)$.
For $\eta,\phi\in C_c^\infty(U)$ put
\[
 \langle K_X,\eta\otimes\phi\rangle
  =\int_N b(k)(dG\eta,dG\phi)\dd V_g
     +\int_U\big(\eta X(G\phi)+\phi X(G\eta)\big)\dd V_g .
\]
This defines a symmetric distribution on $U^2$ by the Schwartz
kernel theorem. Since $GP\eta=\eta$, \eqref{gauge_lin} gives
\begin{equation}\label{B_pair}
 \langle K_X,P\eta\otimes\phi\rangle
      =\int_U b(k-\mathcal L_Xg)(d\eta,dG\phi)\dd V_g .
\end{equation}
Suppose $U$ is connected, $E\subset U$, $X|_E=0$ and
$k=\mathcal L_Xg$ in $U$. By \eqref{B_pair} and symmetry $K_X$
is harmonic in both variables on $U^2$, including the diagonal.
It vanishes on $E^2$ by \eqref{density_eq}, since for sources in
$E$ the restrictions of $G\eta,G\phi$ to $M$ are admissible.
Thus $K_X=0$ on $U^2$ by unique continuation. Taking
$\phi=\alpha\in C_c^\infty(E_0)$ with $E_0\Subset E$ nonempty and open,
the first integral defining $K_X$ equals $\int_U\eta w_\alpha\dd V_g$.
Varying $\eta$ gives
\begin{equation}\label{field}
               Xu_\alpha=-w_\alpha\quad\text{in }U .
\end{equation}

\subsection{Continuation in harmonic coordinates}
By Lemma~\ref{lem_evaluation}, \eqref{field} determines $X$
locally. Thus all such fields agree on overlaps and we may take
the largest such $U$, denoted by $O$. It contains $E$, where $X=0$.
Suppose $O\ne N^\circ$. Near a point of its relative boundary
choose real sources $\alpha_i\in C_c^\infty(E_0)$ giving harmonic
coordinates $x^i=u_{\alpha_i}$ in a ball disjoint from $\overline{E_0}$.
This follows by taking real parts in Lemma~\ref{lem_evaluation}.
Extend $X$ to this ball by
$Xx^i=-w_{\alpha_i}$.
This $H^1$ field agrees with $X$ on the overlap. Put
$k'=k-\mathcal L_Xg$ and $B'=B_{k'}$. Since $Px^i=0$,
\[
          B'x^i=Bx^i+P(Xx^i)=0
\]
by \eqref{gauge_lin}. Thus $C=Jb(k')$ has divergence-free
columns. On separated products \eqref{B_pair} and symmetry give
$P_xK_X=B'_xG$ and $P_yK_X=B'_yG$, with
$B'=-J^{-1}C^{ij}\p_{ij}$. Here $K_X$ denotes the scalar kernel
relative to metric volumes. In particular $K_X$ is locally $L^2$ on separated
products since the elliptic sum has locally $L^2$ right hand side there.
Multiplication by $J$ in the respective
variable gives the normalization in \eqref{H_eq}.
Choose a ball in $O$ with closure in the chart touching the
relative boundary of $O$. Near a point of contact let $W$
be the side inside the ball. On the cross put
\[
 H(x,y)=K_X(x,y)\ \text{if }x\in W,\qquad
 H(x,y)=0\ \text{if }y\in W.
\]
These prescriptions agree on $W^2$ since $K_X$ restricts
to the previous kernel on $O^2$. Since $C=0$ on $W$,
\eqref{H_eq} holds on both parts of the cross. Theorem~\ref{thm_local}(ii)
gives $C=0$. Taking the trace of $b(k')=0$ gives
$(n-2)\tr_g k'/2=0$, hence $k'=0$. Thus $k=\mathcal L_Xg$ in a neighborhood of the
point of contact, contradicting maximality. Thus $O=N^\circ$.

\subsection{The trace of the vector field}
Let us first show that $X\in H^1(N)$ and that $X$ is tangent to
$\p N$. Choose a nonzero nonnegative $\alpha\in C_c^\infty(E_0)$.
By the maximum principle and the boundary point lemma, $t=u_\alpha$
is a boundary defining function. Extend local coordinates $z$ on
$\p N$ by the flow of $\nabla_g t/|dt|_g^2$. Then $g_{ta}=0$ for
each tangential index $a$. By \eqref{field}, $X^t=Xt=-w_\alpha\in H^1_0(N)$. Thus
the mixed components of $k=\mathcal L_Xg$ give
\[
       g_{ab}\p_t X^b=k_{ta}-g_{tt}\p_a X^t\in L^2 .
\]
Integration from an interior slice gives $X\in L^2$ in the collar.
For the covariant components we now have
$\p_a X_b+\p_b X_a=k_{ab}+2\Gamma^i_{ab}X_i\in L^2$, where
$\Gamma^i_{ab}$ are the Christoffel symbols of $g$.
Multiplying the tangential covector by a cutoff in $z$, denote its
components by $Z_a$. On almost every slice, integration by parts gives
\[
 \sum_{a,b}\|\p_a Z_b+\p_b Z_a\|_{L^2_z}^2
   =2\|\p_z Z\|_{L^2_z}^2+2\|\Div_z Z\|_{L^2_z}^2 .
\]
Here the norms and the divergence are Euclidean in the $z$
coordinates. Integrating in $t$ proves the asserted regularity. Tangency follows
from the zero trace of $X^t$.

On $\p M$ the trace of $X$ vanishes on $\Gamma_*$ since $X=0$ in
$E$, and is tangential elsewhere a.e. Take harmonic $u,v$ in $M$
with traces $f\in C_c^\infty(\Gamma)$ and $h\in C_c^\infty(\Gamma_*)$.
Let $w\in H^1(M)$ be the harmonic extension of
$Xf=df(X|_{\p M})\in H^{1/2}(\p M)$. Since $w-Xu$ and $Xv$
have zero trace, the divergence identity used in \eqref{gauge_lin}
gives for the weak Neumann density $\mathcal N_{g,0} w\in H^{-1/2}(\p M)$
\[
 \begin{aligned}
 \langle\mathcal N_{g,0}w,h\rangle
 &=\int_M\langle dw,dv\rangle_g\dd V_g
  =\int_M\langle d(Xu),dv\rangle_g\dd V_g\\
 &=-\int_M b(k)(du,dv)\dd V_g=0 .
 \end{aligned}
\]
Thus $w$ has zero Cauchy data on $\Gamma_*$. Extending by zero
across this patch and applying unique continuation gives $Xf=0$.
Taking $f$ equal locally to each boundary coordinate
completes the proof of Theorem~\ref{thm_tensor}.

\subsection{Proof of Corollary~\ref{cor_scalar}}\label{proof_cor_scalar}
Let $F\in L^2(M)$ be real and orthogonal to the scalar products
of gradients in Corollary~\ref{cor_scalar}. Take
$k=2Fg/(n-2)$, so that $b(k)=Fg^{-1}$. By Theorem~\ref{thm_tensor},
$\mathcal L_Xg=2Fg/(n-2)$. Extend $g$ smoothly and $X,F$ by zero
across a subpatch of $\Gamma$. Since $X|_\Gamma=0$, the equation
continues to hold weakly. Taking its trace-free part gives
$\mathcal K_g X:=\mathcal L_Xg-\frac{2}{n}(\Div_g X)g=0$.
The symbol of the trace-free part of the symmetric
gradient is injective for each nonzero real covector, as one
sees by taking this covector equal to the first coordinate
covector in an orthonormal basis. Applying the formal adjoint
gives an elliptic system, so $X$ is smooth in the enlarged
interior. Lemma~\ref{lem_cubic} now gives
$|\p^3 X|\leq C|j^2 X|$ locally. Along any smooth path
the derivative of the two-jet is bounded by a constant times
its norm in each chart. Starting in the region where $X=0$
and integrating along paths gives $X=0$ and hence $F=0$.
For uniqueness of smooth trace-free conformal Killing tensors
from a finite jet in dimension $n\geq3$ or from their values on
a hypersurface in dimension $n\geq2$, see
\cite[Theorems~1.1 and~1.3]{DS}.

\section{Density of products of solutions. Proof of Theorem~\ref{thm_electric}}\label{sec_electric}
Let $n\geq2$ and assume \eqref{prodreal}. Put $P_j=P_{g,A_j,q_j}$,
so the equations in Theorem~\ref{thm_electric} are
$P_1^\top u=P_2v=0$. Attach the cap $E$ of Section~\ref{sec_cap}
to obtain $N$. Extend $g,A_j$ smoothly, $q_j$ as bounded functions
and $f$ by zero. Perturb $q_j$ in $E$ to make both enlarged
Dirichlet problems invertible. We write $G_j$ for their inverses
and for the corresponding kernels relative to $dV_g$.

\subsection{Using the boundary traces}
We claim that
\begin{equation}\label{cap_pair}
 \int_N f(G_1^\top\alpha)(G_2\zeta)\dd V_g=0,
                   \qquad \alpha,\zeta\in C_c^\infty(E).
\end{equation}
The traces of the restricted solutions lie in $H^{3/2}(\p M)$ and
are supported in $\supp b_0\Subset\Gamma$, but need not be smooth.
By local regularization they belong to the closure $\mathcal X$
of $C_c^\infty(\Gamma)$ in $H^{3/2}(\p M)$. For $L=P_1^\top$ or
$P_2$, let $J_0$ be a bounded right inverse of the trace into $H^2$
and $\Pi$ the quotient onto the cokernel of $L_D$. The admissible
traces in $\mathcal X$ form $\ker(\Pi L J_0)$. By density, the
finite dimensional image of $\mathcal X$ has a basis of images
of traces in $C_c^\infty(\Gamma)$. Correcting smooth approximants
by these traces gives admissible approximants, since the correction
coefficients tend to zero.

For admissible differences $h$, the extension $J_0 h-R L J_0 h$, where $R$ is a
bounded right inverse on the range of $L_D$, solves the equation with trace $h$ and
has $H^2$ norm bounded by $C\|h\|_{H^{3/2}}$. Thus one can approximate the specified
solutions in $H^2$, keeping any null component. Each approximating
solution with smooth trace and each solution on $N$ with smooth
source belongs to $L^\infty$ by $W^{2,p}$ regularity and Sobolev
iteration. Pass to the limit one factor at a time. Since the product
of $f$ and the fixed factor belongs to $L^2$, no uniform $L^\infty$
bound is needed. This gives \eqref{cap_pair}.

\subsection{Continuation from the exterior}
Let $O$ be the component of $N^\circ\setminus\supp f$ containing
$E$. We need the kernel of $G_1 f G_2$ only for $x\in O$.
There the pole of $G_1(x,\cdot)$ stays off the essential support
$\supp f$ of $f$, and we can set
\[
             K_0(x,\cdot)=G_2^\top\big(f(\cdot)G_1(x,\cdot)\big).
\]
Here are the details for arbitrary dimension. Take concentric balls
$B\Subset B'\Subset B''\Subset O$. For $\alpha\in L^2$ supported in
$B'$ the homogeneous estimates up to the boundary give
$\|G_1^\top\alpha\|_{C^0(N\setminus B'')}\leq C\|\alpha\|_2$.
By duality $G_1(\cdot,y)$ is bounded in $L^2(B')$ uniformly for
$y\notin B''$. It solves the first equation there, as is seen
by taking $\alpha=P_1^\top\varphi$, $\varphi\in C_c^\infty(B')$.
Interior regularity gives the same bound in $H^2(B)$. Thus
$f(y)G_1(x,y)\in H^2(B;L^2(N))$. Applying $G_2^\top$ in $y$
commutes with differentiation in $x$, so $K_0\in H^2(B;H^2(N))$ and
\[
      P_{1,x}K_0=0,\qquad P_{2,y}^\top K_0=f(y)G_1(x,y).
\]
Pairing $K_0$ with $\alpha(x)\zeta(y)$ for sources in $E$ gives
the integral in \eqref{cap_pair} by Fubini. Thus $K_0=0$ on $E^2$,
and hence on $O^2$ by unique continuation for the sum, including
across the diagonal.

If $O\ne N^\circ$, take a small interior ball in $O$ tangent at a point of $\supp
f$. Such a ball is obtained by taking a center sufficiently close to an interior
frontier point and increasing its radius to the distance to the frontier. In a chart
at contact write $W$ for the side inside the ball. Set $H=K_0$ for $x\in W$ and
$H=0$ for $y\in W$. These prescriptions agree on the overlap. Multiplying the
respective equations by the metric densities gives \eqref{H_eq} with $B=J f$.
Theorem~\ref{thm_local}(iii) gives $f=0$ near the contact, a contradiction. This
proves Theorem~\ref{thm_electric}.

\subsection{Proof of Corollary~\ref{cor_q}}\label{proof_cor_q}
Let $P_j=P_{g,A,q_j}$ and let $v,u\in H^2(M)$ satisfy
$P_1v=P_2^\top u=0$ with traces in $C_c^\infty(\Gamma)$.
By the inclusion of the Cauchy data sets there is a solution
$w$ of $P_2w=0$ with the same local Cauchy data as $v$. Thus
\[
 P_2(v-w)=(q_2-q_1)v,\qquad
 (v-w)|_{\p M}=0,\qquad \mathcal N_{g,A}(v-w)|_\Gamma=0.
\]
Since $u|_{\p M}$ is supported in $\Gamma$, Green's formula gives
$\int_M(q_2-q_1)uv\dd V_g=0$. Theorem~\ref{thm_electric} with
the indices interchanged gives $q_1=q_2$.

\appendix
\section{Continuation of solutions on a product manifold}\label{app_cross}

We give the continuation arguments of \cite[Lemma~3.2,
Proposition~3.3, Lemma~3.4 and Proposition~3.5]{OAI} for $n\geq2$,
allowing smooth complex first order terms and bounded complex
potentials. See also \cite[Section~3]{OAIunit}. In the proof of
the extension from a cross we use a minimization argument in
place of the expansion in a common basis.

\subsection{A local Carleman estimate and unique continuation}
Let $L=-\Delta_g+Z+Q$ where $g$ is a smooth metric, $Z$ a smooth
complex vector field acting by $Zu=du(Z)$ and $Q\in L^\infty$. We use the metric $g$ throughout this argument
and write $\|\cdot\|$ and $(\,\cdot\,,\,\cdot\,)$ for the norm
and inner product in $L^2(dV)$, $dV=dV_g$.
A smooth real weight $\psi$ is strict at a point if $d\psi\ne0$ there and
\begin{equation}\label{strict}
 \Hess\psi(e,e)+\Hess\psi(v,v)>0,\quad
 e=\nabla\psi/|d\psi|,\quad v\perp e,\quad |v|=1 .
\end{equation}
For $w\in C_c^\infty$ supported near such a point and $\tau$ large,
\begin{equation}\label{carleman}
 \tau^3\norm{e^{\tau\psi}w}^2+
 \tau\norm{\nabla(e^{\tau\psi}w)}^2
 \leq C\norm{e^{\tau\psi}Lw}^2 .
\end{equation}
For the principal part take $w$ real and set $v_0=e^{\tau\psi}w$. The symmetric and
skew-symmetric parts of the conjugated negative Laplacian are
$A=-\Delta-\tau^2|d\psi|^2$ and
$B=\tau(2\nabla\psi\cdot\nabla+\Delta\psi)$. Integration by parts gives
\begin{align*}
 ([A,B]v_0,v_0)
 &=4\tau\int\Hess\psi(\nabla v_0,\nabla v_0)\dd V\\
 &\quad+\int(4\tau^3\Hess\psi(\nabla\psi,\nabla\psi)
                     -\tau\Delta^2\psi)|v_0|^2\dd V .
\end{align*}
Add $4m\tau(Av_0,v_0)$, where the constant $m$ is chosen so that
\[
  -\min_{v\perp e,\ |v|=1}\Hess\psi(v,v)<m<\Hess\psi(e,e)
\]
near the point. The tangential form
and the coefficient of $\tau^3$ are then positive. The remaining
gradient terms are bounded, after absorbing half the tangential
form, by $C\tau\norm{\nabla_e v_0}^2\leq
C\tau^{-1}\norm{Bv_0}^2+C\tau\norm{v_0}^2$. The term added is
bounded by $\norm{Av_0}^2/2+C\tau^2\norm{v_0}^2$. Expanding the square of
$A+B$ proves the estimate for the Laplacian. Apply it to real and
imaginary parts, absorbing the lower order terms and, on compact
sets of strictness, the commutators with a partition of unity.
By approximation \eqref{carleman} holds for compactly supported
$H^2$ functions as well.

Let us recall why this estimate gives the unique continuation
used in the paper. In normal coordinates centered at $p$,
$\psi=|x|^{-1}$ satisfies \eqref{strict} for $0<|x|<R$ when
$R$ is small. Indeed the two Euclidean Hessian terms sum to
$|x|^{-3}$, and the errors are $O(|x|^{-1})$. If $Lw=0$ and
$w$ vanishes near $p$, apply \eqref{carleman} to $w$ times a
cutoff equal to one on $|x|\leq R/2$ and zero on $|x|\geq3R/4$.
The support is contained in a compact subannulus. Letting
$\tau\to\infty$ gives $w=0$ on every smaller ball of radius
less than $R/2$. The available $R$ is locally uniform in $p$,
so the conclusion propagates on a connected open set. This
also applies to $L_{1,x}+L_{2,y}$ in the product metric.
Interior $L^2$ distributional solutions belong to $H^2_{\rm loc}$
by elliptic regularity. For zero Dirichlet and normal data on a
boundary patch extend the solution by zero and the coefficients
across the patch. Green's formula gives the equation across it.

\subsection{Extension from a cross}
We use the notation of Section~\ref{sec_cross}. The proof by
regularized least squares treats the two interpolation exponents
symmetrically although we minimize in only one variable.

\begin{lemma}\label{lem_cross}
Let $\Omega_j$ be bounded connected coordinate domains and let
$S_j,O_j\Subset \Omega_j$ be nonempty open sets. Assume that for $L_jw=0$
in $\Omega_j$ there holds
\begin{equation}\label{interpolation}
 \norm{w}_{L^2(O_j)}\leq C\norm{w}_{L^2(S_j)}^{\sigma_j}
                   \norm{w}_{L^2(\Omega_j)}^{1-\sigma_j},\qquad
 0<\sigma_j<1,\quad \sigma_1+\sigma_2>1 .
\end{equation}
A joint solution $F$ of $L^2$ norm at most $M$ on
$(\Omega_1\times S_2)\cup(S_1\times \Omega_2)$ extends to $O_1\times O_2$.
On smaller product boxes its $H_x^2H_y^2$ norm is at most $CM$, and for smooth
coefficients its $C^k$ norm is at most $C_kM$.
\end{lemma}

\begin{proof}
We approximate $F$ by joint solutions on the whole product.
For $0<\epsilon\leq1$ and a.e.\ $y\in\Omega_2$ let $F_\epsilon(\cdot,y)$
minimize
\[
  \|w-F(\cdot,y)\|_{L^2(S_1)}^2+\epsilon^2\|w\|_{L^2(\Omega_1)}^2
\]
over the closed subspace of solutions to $L_1w=0$ in $L^2(\Omega_1)$.
Let $R$ be restriction from this subspace to $L^2(S_1)$ and
$R^*$ its Hilbert space adjoint. The minimizer is
$(R^*R+\epsilon^2 I)^{-1}R^*F(\cdot,y)$. Since this operator
acts only in $x$, we have $L_{2,y}F_\epsilon=0$.

Compare with $w=0$ for $y\in\Omega_2$ and with $w=F(\cdot,y)$
for $y\in S_2$. With $D=F_\epsilon-F_{\epsilon/2}$ and
$\|\cdot\|_U=\|\cdot\|_{L^2(U)}$ we obtain
\[
 \|D\|_{S_1\times S_2}\leq C\epsilon M,\quad
 \|D\|_{\Omega_1\times S_2}+\|D\|_{S_1\times\Omega_2}\leq CM,\quad
 \|D\|_{\Omega_1\times\Omega_2}\leq C\epsilon^{-1}M ,
\]
where $L^2$ is taken relative to product volume.
Applying \eqref{interpolation} first
in $x$ and then in $y$, using H\"older's inequality to integrate
each estimate, we deduce that
\[
 \|D\|_{O_1\times O_2}\leq CM\epsilon^{\sigma_1+\sigma_2-1}.
\]
Since $\|F_1\|_{\Omega_1\times\Omega_2}\leq M$, summing over
$\epsilon=2^{-k}$ gives a joint solution of norm at most $CM$.
The same comparisons give $\|F_\epsilon-F\|_{S_1\times S_2}\leq
\epsilon M$ and a bound $2M$ on each arm. Interpolating in one
variable gives convergence to $F$ on each overlap. The remaining
assertion follows by interior estimates first in one variable and then in the other.
Differentiation in either variable preserves the equation in the other.
\end{proof}

\subsection{The mixed Hessian condition}
\begin{proof}[Proof of Proposition~\ref{prop_germ}]
Fix a point of $\{\rho=0\}$ and use $a_i,\mathcal Q$ from
\eqref{mixedtest}. To apply \eqref{carleman} in each variable
we seek functions $\psi_i$ vanishing at the respective points
with $d\psi_i=d_i\rho$ there, satisfying \eqref{strict} and
\begin{equation}\label{gap}
 \psi_1(x)+\psi_2(y)
 \leq \rho+K\rho^2/2-c(|x|^2+|y|^2)
\end{equation}
in centered coordinates. Write a tangent vector to $\{\rho=0\}$
as $Z=(ta_1+u,-ta_2+v)$, where $u\perp a_1$ and $v\perp a_2$.
Put $U=|u|^2/|a_1|^2$ and $V=|v|^2/|a_2|^2$. Then
\[
 \mathcal Q(Z,Z)=A t^2+2t\,l(u,v)+D(u,v),
\]
where $l$ is linear and $D$ is quadratic in $(u,v)$.
By \eqref{mixedtest}, $D+A(U+V)/2>0$ for $U=V\ne0$.
We claim that for some $\mu+\nu=A$ the form $D+\mu U+\nu V$
is positive definite. Indeed, maximize over $\mu$ the minimum of
this form on $U+V=1$. The minimum tends to $-\infty$ at both
ends. At a maximum the eigenspace for the least eigenvalue
relative to $U+V$ contains a unit vector with
$U=V$. Otherwise $U-V$ is definite on this eigenspace and a small
change of $\mu$ increases the minimum by compactness.
This proves the claim.

Prescribe the Hessian of $\psi_1$ on $t a_1+u$ to be
\[
        (\mu-\epsilon)t^2+2t\,l(u,0)-(\mu-2\epsilon)U
\]
and that of $\psi_2$ on $-t a_2+v$ by the same expression with
$\nu,l(0,v),V$. Both satisfy \eqref{strict}. For small $\epsilon>0$
the difference between $\mathcal Q$ and their sum is positive
definite on the tangent space. Adding $K\,d\rho^{\otimes2}$ for
large $K$ makes it positive definite at the point on the full space,
giving \eqref{gap} by Taylor's formula.

In coordinates $(s_i,z_i)$ with $s_i=\psi_i$ choose $R$ small
so that $1+K\rho/2>0$. Fix $0<\ell\ll R^2$, put $b=\ell-\ell^3$ and set
\[
          \Omega_i=\{-\ell<s_i<b,\ |z_i|<R\}.
\]
The closed top and lateral faces of either cylinder times the
other closed cylinder lie in $\{\rho>0\}$. Indeed, at the top
$s_1+s_2\geq-\ell^3$ and the quadratic gain in \eqref{gap} is
at least $c'\ell^2$. On the sides it is at least $c'R^2$.

For $0<\delta<\ell^3/4$ small apply \eqref{carleman} with a product
of cutoffs making the transition at distances between $\delta$
and $2\delta$ from the respective faces. Take
$S_i\Subset\Omega_i$ near the top and sides, containing the
corresponding derivative supports and the slice $s_i=b-4\delta$,
$|z_i|\leq R/2$. The two closed arms still lie in $\{\rho>0\}$.
On $O_i=\{-\delta<s_i<b-3\delta,\ |z_i|<R/2\}$ this gives
\[
 e^{-\tau\delta}\|w\|_{O_i}\leq C_\delta
 \big(e^{\tau b}\|w\|_{S_i}+e^{\tau(-\ell+2\delta)}\|w\|_{\Omega_i}\big)
\]
by interior estimates. Balancing the terms gives \eqref{interpolation}
with $\sigma_i=(\ell-3\delta)/(b+\ell-2\delta)>1/2$ for small
$\delta$. Bounded optimizing parameters only change the constant.
Lemma~\ref{lem_cross} applies. Since $\p_{s_2}\rho=1$ at the point,
every nearby point of $\{\rho>0\}$ in the product can be joined
to the slice $s_2=b-4\delta$ by increasing $s_2$ within this set.
The two solutions therefore agree by unique continuation.
\end{proof}

\begin{remark}\label{rem_band}
Consider a compact band in continuous product coordinates $(z,s)$,
with the solution given near the top and any lateral boundary. Assume that increasing $s$ at fixed $z$ preserves this prescribed
region.
Assume also that at each point of a level $s=s_0$ outside
the prescribed region, a solution given on the side $s>s_0$
admits a local extension across the level.
We continue from the top downwards. At the infimum of the levels
reached we have a solution strictly above that level, by uniqueness.
Cover the remaining compact part of the level by finitely many
extension neighborhoods and restrict the extensions to product
boxes about the level. Each overlap component meets the known
side by increasing $s$, also for overlaps with the prescribed
region. The extensions therefore agree and we cross the level.

For a compact family satisfying \eqref{mixedtest}, one obtains
uniform widths and $L^2$ bounds. Indeed, fix the weights,
cylinders and cutoffs at one point. The closed arms of the cross
lie strictly on the known side, the weights are strict on the
cutoff supports and the output contains a smaller neighborhood
of the point. These properties persist under small smooth
perturbations of the metrics and defining function. Thus we can
keep the same exponents in \eqref{interpolation}, and the dyadic
sum in Lemma~\ref{lem_cross} is bounded by a constant times
$(1-2^{1-\sigma_1-\sigma_2})^{-1}$. A finite cover gives the
assertion. Only uniform bounds on the lower order coefficients
are needed in \eqref{carleman}.
\end{remark}

\subsection{Continuation with fixed separation}
\begin{proof}[Proof of Lemma~\ref{lem_preparation}]
Take boundary normal coordinates $x=(x',x_n)$, $y=(y',y_n)$
for $g_1$ along the interface, with $x_n=\psi_0(x)$ and an
orthonormal tangential frame at zero. Thus $g_j(0)=I$. Write
$e_n=(0,\ldots,0,1)$ and use Euclidean norms in these coordinates.
Denote by $d$ the separation and by $\mathsf{h}$ the normalized
height of the lower endpoint, so that
\[
 d=|x-y|,\qquad \omega=(x-y)/d,\qquad
 \mathsf{h}=\frac{\min\{x_n,y_n\}}{d}.
\]
On a small chart $d_{g_1}(x,y)\leq 2d$, so \eqref{cone} lies in
$\{\mathsf{h}<2A\}$. We continue from $\mathsf{h}<0$ to $\mathsf{h}<A'=2A+1$,
leaving room for interior estimates. We use $(y',d,\omega,\mathsf{h})$ as continuous
coordinates off the diagonal. Changing $\mathsf{h}$ amounts to translating
both points in the last coordinate.

At a pair $(x_0,y_0)$ with $\mathsf{h}=c$ put $d_{\mathrm{ref}}=|x_0-y_0|$. Translate
parallel to the interface and dilate by $d_{\mathrm{ref}}^{-1}$ so that $y'=0$,
$d=1$. The normalized pairs for $0\leq c\leq A'$ form a compact
set since $y_n=c+\max\{-\omega_n,0\}$. Shrinking the chart makes
both rescaled metrics close to $I$ on bounded sets. In (i) multiply
the kernels by $d_{\mathrm{ref}}^{n-2}$ as in \eqref{dilation}. The data
on separated sets are then uniformly bounded, as are all fixed
derivatives of the source, by interior estimates for $G$. In (ii)
the chain rule applied to $B=-C^{ik}\p_{ik}$ introduces first
order terms with $L^2$ coefficients but no derivatives of $C$. In (iii) we only
continue on separated boxes, with no uniform bounds required as their size shrinks.
We use the subtraction
at the end of Section~\ref{sec_cross} throughout.

Suppose $c>0$, with $y_n\leq x_n$ at the pair in question. Use
\[
                  \rho=c|x-y|-y_n.
\]
The side $\rho>0$ is contained in $\{\mathsf{h}<c\}$, also when the heights
are equal. For the Euclidean metrics the Hessian on $(U,V)$ is
$c|\Pi(U-V)|^2/d$, where $\Pi$ projects onto $\omega^\perp$.
For the second pair in \eqref{mixedtest} we have
\[
 \Pi v_1=v_1,\qquad |v_1|=1/c,\qquad
 |v_2|=1/|c\omega+e_n|\leq1/\sqrt{1+c^2}<1/c .
\]
This proves strictness. Interchange the roles when $x_n<y_n$.

It remains to start at $c=0$. Let the lower point be $y$, so that
$y=0$ and $|x|=1$ after normalization. Writing
$\operatorname{Ann}(b,c)=\{b<|x|<c\}$, take in Lemma~\ref{lem_cross}
\[
 \Omega_1=\operatorname{Ann}(1/2,3/2),\quad O_1=\operatorname{Ann}(9/10,11/10),
 \quad S_1=B(-e_n,1/10).
\]
For small $\eta>0$ take $\Omega_2,O_2,S_2$ to be concentric
balls about $-e_n/8$ of radii $1/4,1/8+\eta,1/8-\eta$,
respectively. The domains are separated
and both $S_j$ lie in the exterior. Before using Lemma~\ref{lem_cross},
subtract the particular solution from Section~\ref{sec_cross} on
the whole product of the annulus and the ball. The Dirichlet
problem in the second variable is coercive after scaling back to
the original chart, also when the second domain is the annulus. For concentric balls of radii
$a<b<c$ in increasing order, \eqref{interpolation} holds with
\[
 \sigma=\frac{b^{-1}-(c')^{-1}}{(a')^{-1}-(c')^{-1}},
 \qquad 0<a'<a<b<c'<c .
\]
Indeed use the inverse Euclidean radius in \eqref{carleman},
which is strict on the closed annulus for both rescaled metrics,
and cut off in $(a',a)$ and $(c',c)$. Optimization gives the formula.
A finite chain of overlapping balls in $\Omega_1$ and compactness
of $\overline O_1$ give a fixed $\sigma_1>0$. In $\Omega_2$ take
$a'=1/8-2\eta$, $c'=3/16$. Then $\sigma_2\to1$, so we fix $\eta>0$
small with $\sigma_1+\sigma_2>1$. The extension agrees with the
prescribed solution on $O_1\times S_2$. Unique continuation for
the elliptic sum gives agreement on
$O_1\times(O_2\cap\{y_n<0\})$ and
$(O_1\cap\{x_n<0\})\times O_2$. The same proof applies with the
geometric roles reversed.

We use the gluing argument of Remark~\ref{rem_band} in $(y',d,\omega,\mathsf{h})$ with the
direction reversed. Restrict the boxes to a common interval about
$\mathsf{h}=c$. Their overlaps meet the known side by translating both
points downwards. Even at equal heights the part of each box
where $\mathsf{h}<c$ is connected and meets the side used for extension.
At $c=0$ compactness in $\omega$ gives a common width $\delta>0$.
For $\delta/2\leq c\leq A'$ take a finite cover of the normalized
pairs, treating each choice of the lower endpoint on a closed set.
Indeed the Euclidean lower bound at $d=1$,
$c(c^{-1}-(1+c^2)^{-1/2})^2$, has a positive minimum on this
interval. The inputs in the extension argument are compactly contained in
$\{\rho>0\}\subset\{\mathsf{h}<c\}$. Thus for some $\eta>0$ all inputs
have $\mathsf{h}<c-\eta$, and the output neighborhoods cover a strip of
width $\eta$ about the level in the normalized coordinates.
These choices persist for the rescaled metrics sufficiently close
to $I$. In the original coordinates the inputs have separation
comparable to $d$ and their distance to zero is at most
$C_A(|y'|+d)$. Thus at each step of size $\eta/2$ we need only
shrink the chart by a fixed factor. In (i) the normalized
particular solution is uniformly bounded in $L^2$ by coercivity
on the fixed separated domains. If the preceding bound for $H$
is $K d^{2-n}$, Lemma~\ref{lem_cross} and interior estimates
therefore give $C_A(1+K)d^{2-n}$ on the next strip. Only
finitely many steps are needed for fixed $A$. After shrinking the
chart, each pair in \eqref{cone} lies at the center of a product
of balls of radius $c_A d$ in $\{\mathsf{h}<A'\}$ with separation
comparable to $d$. Interior estimates give the derivative bounds.
\end{proof}

\subsection{Continuation near the diagonal}
\begin{corollary}\label{cor_puncture}
Let $U,W$ be as in Section~\ref{sec_cross}, $g_1=g_2$ and
$n\geq2$. A joint solution of $L_{1,x}F=L_{2,y}F=0$ on
$((W\times U)\cup(U\times W))\setminus\diag$ extends uniquely
to $(V\times V)\setminus\diag$ for some neighborhood $V$ of zero.
\end{corollary}
\begin{proof}
Use Lemma~\ref{lem_preparation} and Proposition~\ref{prop_spheres}
without the particular solution. Prescribe the given joint
solution on both arms of the cross throughout the continuation.
No vanishing or size assumption is needed. Fix the dilation
and choose a ball $V\Subset Y^\circ$ containing zero with $t<0$
and diameter less than $R$. Let $s$ tend to zero. The continued
solutions agree on the overlaps in \eqref{spheres} by unique continuation
from larger separation along each ray, and $r_s\to0$ uniformly on
$\overline V$. Uniqueness follows by connectedness.
\end{proof}

For unequal metrics the following consequence of
Proposition~\ref{prop_germ} explains the difficulty in reaching
the diagonal. We take smooth lower order coefficients.
\begin{proposition}\label{prop_punctured}
Let $n\geq2$, let $V\subset U$ be open and connected and let
$F$ be a joint solution on
$V^2\setminus\diag$. If $g_1$ and $g_2$ are not proportional at some point of $V$,
then $F$ extends as a joint solution to $V^2$.
\end{proposition}
\begin{proof}
Take $p$ where the metrics are not proportional. Choose
$0\ne\xi\in T_p^*U$ such that $b_j=g_j^{-1}\xi/|\xi|_{g_j}^2$
are distinct. Otherwise $g_2^{-1}g_1$ preserves every line.
In coordinates centered at $p$ regard $\xi$ as a linear form,
choose a linear form $\ell$ with $\ell(b_1-b_2)>0$ and set
\[
 \phi(x)=\xi(x)+L\,\xi(x)\ell(x),\qquad \rho(x,y)=\phi(x)-\phi(y).
\]
At $(p,p)$ the pairs in \eqref{mixedtest} are $(b_1,b_2)$ and
$(v_1,v_2)$ with $\xi(v_j)=0$. Since $\xi(b_j)=1$, the left
hand side is $2L\ell(b_1-b_2)+O(1)$ uniformly in the $v_j$.
For large $L$, Proposition~\ref{prop_germ} continues $F$ from
$\rho>0$ through $(p,p)$. This extension agrees with $F$ by
unique continuation on a smaller connected punctured product.

We now propagate this extension along the diagonal. Let $B\Subset V$
be any sufficiently small ball containing a point $p$ where
the extension is known. For each $x\in B$ solve the Dirichlet
problem for $L_2$ in $B$ with boundary value $F(x,\cdot)$.
The solution depends smoothly on $x$ and is annihilated by
$L_{1,x}$ by uniqueness. For $x$ near $p$ the known extension
fills the only missing point $y=x$ of $F(x,\cdot)$ in $B$.
Dirichlet uniqueness thus gives equality for these $x$, and
unique continuation gives equality on $B^2\setminus\diag$.
The set of points admitting an extension is open and also closed
in $V$, since any sufficiently small ball about a limit point
contains such a point. This proves the assertion.
\end{proof}

\section{Two facts about jets}\label{app_jets}

\subsection{Point evaluations}
We adapt the argument of \cite[Lemma~2.3]{OAI} and
\cite[Lemma~2.3]{OAIunit} to nonsymmetric operators and include
boundary jets. Let $(N,g)$ be
a smooth compact connected Riemannian manifold of dimension at
least two with smooth nonempty boundary. Let $L=-\Delta_g+Z+Q$
have smooth complex coefficients of lower order, with $Z$ a
vector field acting by $Zu=du(Z)$. Assume that the
Dirichlet realization is invertible, with inverse $R$. Let
$E_0\Subset N^\circ$ be a nonempty open set and set
$u^f=Rf$ for $f\in C_c^\infty(E_0;\C)$. Write $\nu$ for the
exterior unit normal and $d_{\p N}$ for the tangential differential.

\begin{lemma}\label{lem_evaluation}
The first jets $(u^f,du^f)$ at finitely many distinct interior
points and the tangential jets $(\p_\nu u^f,d_{\p N}(\p_\nu u^f))$
at finitely many distinct boundary points can be prescribed
simultaneously.
\end{lemma}
\begin{proof}
Let $T$ be a linear form in these jets annihilating all $u^f$.
For $F\in C^\infty(N)$ set $w(F)=T(RF)$. By elliptic regularity
$w$ has finite order. It vanishes in $E_0$ and satisfies
$L^\top w=T$ in $N^\circ$, since
$\langle L^\top w,\varphi\rangle=w(L\varphi)=T(\varphi)$ for
$\varphi\in C_c^\infty(N^\circ)$.
Off the selected interior points, $w$ is smooth by elliptic
regularity and vanishes by connectedness and unique continuation.
At each selected interior
point $L^\top$ raises the order of a nonzero point distribution
by two, as it multiplies its leading
polynomial by the principal symbol. Thus $w$ and $T$ are supported
on $\p N$.

By a cutoff in a shrinking collar, $w$ annihilates functions
vanishing to sufficiently high order on $\p N$. For any smooth
$h$ on $\p N$ choose $v$ with $v|_{\p N}=0$, $\p_\nu v=h$ and
$Lv$ vanishing to that order. Indeed the equation determines
successively the normal derivatives in a finite Taylor polynomial.
Then $T(v)=w(Lv)=0$. Varying $h$ gives $T=0$.
\end{proof}

\subsection{The conformal Killing equation}
The following elementary consequence of the conformal Killing
equation is used in Sections~\ref{sec_diagonal} and \ref{sec_tensor}.
We recall the calculation in \cite[Lemma~6.5]{OAIunit}. For
a vector field $Z$ let
$\mathcal K_g Z=\mathcal L_Zg-\frac2n(\Div_gZ)g$.

\begin{lemma}\label{lem_cubic}
Let $n\geq3$. At each point the map taking the third derivatives
of $Z$ to the principal part of the second derivatives of
$\mathcal K_g Z$ is injective. In particular, on relatively
compact coordinate patches we have
\[
      |\p^3 Z|\leq C\big(|\p^2\mathcal K_g Z|+|j^2 Z|\big).
\]
\end{lemma}
\begin{proof}
Choose coordinates in which $g$ is Euclidean at the point.
The principal part is obtained by freezing the metric there.
It suffices to consider a vector field $Z$ whose components
are homogeneous cubic polynomials and which satisfies
$\p_i Z_j+\p_j Z_i=2\vartheta\delta_{ij}$, where
$\vartheta=\Div Z/n$ and $\delta_{ij}$ are the components
of the Euclidean metric used to lower indices. Differentiating
and permuting indices
gives
\[
 \p_{ij}Z_k=\delta_{ik}\p_j\vartheta+\delta_{jk}\p_i\vartheta
                -\delta_{ij}\p_k\vartheta .
\]
Taking the divergence in $k$ gives
$(n-2)\p_{ij}\vartheta+\delta_{ij}\Delta\vartheta=0$. Taking the trace gives
$\Delta\vartheta=0$. Thus $\vartheta=0$ and $Z=0$ by homogeneity. The argument
applies to complex fields by linearity.
The estimate follows by finite dimensionality and compactness.
\end{proof}

\medskip
\pdfbookmark[1]{Acknowledgements}{acknowledgements}
\noindent\textbf{Acknowledgements.}\enspace
C.I.C. was supported by the National Science and Technology Council
of Taiwan, grant~\mbox{113-2115-M-A49-018-MY3}.
The research of K.K. is partially supported by the National
Science Foundation (DMS~2408793). The research of G.U. is
partially supported by the National Science Foundation. The authors acknowledge the use of AI tools in the development of this work and take full responsibility for its mathematical content.

\raggedbottom
\begingroup
\raggedright
\renewcommand{\baselinestretch}{1.0}\selectfont

\endgroup
\end{document}